\documentclass[a4paper]{article}
\usepackage{graphicx} 

\usepackage{a4wide}
\usepackage{xcolor}
\usepackage{enumitem}
\usepackage{amssymb,amsmath,amsthm,amsbsy}
\usepackage{tikz}
\usepackage{pgfplots}
\pgfplotsset{compat=1.18}
\usepgfplotslibrary{groupplots,fillbetween}
\usepackage{booktabs}

\newtheorem{corollary}{Corollary}

\newtheorem{theorem}{Theorem}

\newtheorem{remark}{Remark}
\newtheorem{example}{Example}

\usepackage[
    backend=biber,
    doi=true,
    isbn=false,
    url=false,
    eprint=false,
    giveninits=true,
    style=alphabetic,
    defernumbers=false,
    sorting=none,
    maxbibnames=99]{biblatex}
\usepackage[colorlinks = true, linkcolor = blue, citecolor = blue, urlcolor = blue]{hyperref}
\usepackage{cleveref}

\def\N{\mathbb{N}}

\def\R{\mathbb{R}}

\definecolor{myBlue1}{RGB}{101,149,239}  
\definecolor{myBlue2}{RGB}{113,104,238} 
\definecolor{myBlue3}{RGB}{30,144,255} 
\definecolor{myGreen1}{RGB}{154,204,50} 
\definecolor{myGreen2}{RGB}{69,169,0} 
\definecolor{myGreen3}{RGB}{154,205,50} 
\definecolor{myGreen4}{RGB}{105,139,34} 
\definecolor{myRed1}{RGB}{210,105,30} 
\definecolor{myRed2}{RGB}{165,42,42} 
\definecolor{myRed3}{RGB}{139,26,26} 
\definecolor{lightgray}{RGB}{175,175,175} 
\definecolor{myLGray}{RGB}{225,225,225} 
\definecolor{mycolor0}{rgb}{0.66,0.66,0.66}
\definecolor{mycolor4}{rgb}{0.00000,0.44700,0.74100}
\definecolor{mycolor1}{rgb}{0.85000,0.32500,0.09800}
\definecolor{mycolor2}{rgb}{0.92900,0.69400,0.12500}
\definecolor{mycolor3}{rgb}{0.67000,0.74700,0.14100}
\definecolor{mycolor5}{rgb}{0.49400,0.18400,0.55600}
\definecolor{mycolor6}{rgb}{0.85000,0.32500,0.09800}%
\newcommand{\calR}{\ensuremath{\mathcal{R}} }

\newcommand{\ddt}{\ensuremath{\frac{\text{d}}{\text{d}t}} }

\pgfplotsset{
    sirbase/.style={
        width=0.37\textwidth,
        height=0.30\textwidth,
        scale only axis,
        tick label style={font=\scriptsize},
        label style={font=\small},
        title style={font=\small},
        legend style={font=\scriptsize, draw=none, fill=none,
                      cells={anchor=west}, inner sep=1pt},
        every axis plot/.append style={line width=0.8pt},
        grid=major,
        grid style={lightgray!40, line width=0.3pt},
        axis line style={lightgray!80!black},
    },
    sirS/.style={color=mycolor4},              
    sirI/.style={color=mycolor1},              
    sirR/.style={color=mycolor3},              
    sirN/.style={color=black},                 
    sirTheory/.style={color=mycolor5, dashed}, 
    sirSharp/.style={color=mycolor2, dashed, line width=1.3pt},
    sirData/.style={only marks, mark=*, mark size=0.6pt, color=mycolor0},
}

\newcommand{\expZeroMinSIR}{1.07\cdot 10^{-20}}
\newcommand{\expZeroMaxN}{1.1111}

\newcommand{\expOneSmallTauRatioMax}{11.2}
\newcommand{\expOneSplitErrReal}{0.5}
\newcommand{\expOneSplitMaxReal}{24}
\newcommand{\expOneBetaCrit}{4.904}

\newcommand{\expTwoRateZero}{0.099}
\newcommand{\expTwoRateThirty}{0.018}
\newcommand{\expTwoPeakShift}{528}
\newcommand{\expTwoPeakDrop}{64}
\newcommand{\expTwoFitRZero}{1.38}
\newcommand{\expTwoFitRZeroBias}{31}

\newcommand{\expTwoPeakPrevErr}{-58}
\newcommand{\expTwoAttackErr}{-43}
\newcommand{\expTwoCovidTauLo}{4.5}
\newcommand{\expTwoWinLo}{58}
\newcommand{\expTwoWinHi}{79}

\newcommand{\expThreeRItaly}{0.200}
\newcommand{\expThreeRItalyLo}{0.189}
\newcommand{\expThreeRItalyHi}{0.220}
\newcommand{\expThreeRLiberia}{0.0475}
\newcommand{\expThreeCovidRode}{2.53}
\newcommand{\expThreeCovidRdelay}{6.89}
\newcommand{\expThreeCovidFactor}{2.72}
\newcommand{\expThreeEbolaRode}{1.48}
\newcommand{\expThreeEbolaRdelay}{2.37}
\newcommand{\expThreeBetaDelay}{0.90}
\newcommand{\expThreeRtable}{0.105}
\newcommand{\expThreeLockDay}{14}
\newcommand{\expThreeTzeroOde}{25}
\newcommand{\expThreeTzeroDelay}{21}
\newcommand{\expThreeAbove}{3.4}
\newcommand{\expThreeBelow}{2.8}
\newcommand{\expThreeBias}{-0.05}
\newcommand{\expThreeLockRedOde}{70}
\newcommand{\expThreeLockRedDelay}{91}
\newcommand{\expThreeLockBetaOne}{1.41}
\newcommand{\expThreeLockBetaTwo}{0.13}
\newcommand{\expThreeLockSse}{15.1}
\newcommand{\expThreeLockPeak}{18}
\newcommand{\expThreeDataPeak}{28}
\newcommand{\expThreeLagBest}{3}
\newcommand{\expThreeLagSse}{12.7}
\newcommand{\expThreeRmseOde}{0.29}
\newcommand{\expThreeRmseDelay}{0.35}
\newcommand{\expThreeRedOde}{67}
\newcommand{\expThreeRedDelay}{90}
\newcommand{\expThreeBetaOdeOne}{0.35}
\newcommand{\expThreeBetaDelayOne}{0.98}

\newcommand{\expFourTauRate}{1.05}
\newcommand{\expFourJumpOne}{1.3\cdot 10^{-6}}
\newcommand{\expFourJumpTwo}{2.2\cdot 10^{-2}}

\title{Positivity of an SIR model with delay}
\author{Robert Altmann \and Andreas Rupp}
\date{%
\centering
\begin{minipage}{.9\textwidth}
\small \textbf{Robert Altmann}, Institute of Analysis and Numerics, Otto von Guericke University Magdeburg, Universitätsplatz 2, 39106 Magdeburg, Germany \texttt{robert.altmann@ovgu.de}
\end{minipage}\\[1ex]
\begin{minipage}{.9\textwidth}
\small \textbf{Andreas Rupp}, Department of Mathematics, Saarland University, 66123 Saarbrücken, Germany, \texttt{andreas.rupp@uni-saarland.de}
\end{minipage}%
}

\begin{document} 

\maketitle
\begin{abstract}
 We study an SIR model in which the incidence term is evaluated at a fixed delay in \emph{both} of its factors, representing latency without introducing an exposed compartment. Because the loss term of the susceptible equation is delayed as well, the usual sign criteria do not apply and non-negativity of solutions becomes a genuine question. We prove that the solution stays positive and the total population bounded for \emph{every} delay $\tau>0$, provided the initial population lies below a threshold determined by the birth and the transmission rate and the product of these two rates is bounded by four times the square of the smallest mortality rate. These conditions admit super-critical regimes up to a basic reproduction number $\calR_0\le4$. The implicit Euler discretization inherits both properties for every grid-aligned step size.  A numerical study shows that the condition on the initial population is attained and a formal large-delay argument identifies the logistic map with parameter $\calR_0$ as the $\tau\to\infty$ limit. Hence, $\calR_0=4$ emerges as the asymptotic obstruction. Finally, we apply the model to data from the 2014 Ebola outbreak and the early COVID-19 outbreak in Italy.
\end{abstract}
\section{Introduction}

SIR models, which distinguish between susceptible $S$, infected/infectious $I$, and removed/recovered $R$ individuals, are among the simplest yet most commonly used ODE models for describing epidemic outbreaks. Their model equations (with slight variations among different applications) read
\[
 \dot S = \Lambda - \beta S I - \mu_S S, \qquad \dot I = \beta S I - (\gamma + \mu_I) I, \qquad \dot R = \gamma I - \mu_R R,
\]
where all parameters are non-negative and potentially time-dependent. Particular attention is paid to understanding the parameters \( \beta, \gamma > 0 \) and \( \mu_I \ge 0 \), representing the transmission rate, the average number of infected individuals recovering per unit of time (the recovery rate), and the disease-induced mortality rate, respectively. The remaining parameters are the birth rate $\Lambda > 0$ and the natural mortality rates $\mu_S, \mu_R \ge 0$ of the susceptible and the removed compartment. Note that it is $\beta S$, not $\beta$ itself, that gives the number of susceptibles infected by one infectious individual per unit of time. In classical homogeneous-mixing models, \(\beta\) is often decomposed as \(\beta = c p\), where \(c\) is the average contact rate and \(p\) the probability of infection per contact, while \(\gamma^{-1}\) is interpreted as the mean infectious period; see, e.g., \cite{KermackMcKendrick1927,Hethcote2000,KeelingRohani2008,BrauerCastilloChavez2012}. 

One key advantage of this model is that the temporal evolution of the outbreak in normalized form can be understood in terms of a single constant, the basic reproduction number
\[
    \calR_0 
    = \frac{\beta S^*}{\gamma + \mu_I} 
\]
with the disease-free susceptible level~$S^*$. It represents the expected number of secondary infections produced by a single infected individual in a completely susceptible population. Among other relevant information that can be derived from this number, it serves as a threshold parameter that determines the existence and stability of certain fixed points; cf.~\cite{TraTAPC25}. 

Quantitative applications of SIR models to real outbreaks typically come with explicit numerical values for the rates \(\beta\), \(\gamma\), and, if present, \(\mu_I\). For the 2014 Ebola outbreak in Liberia, Rachah and Torres adopt such values to reproduce the observed epidemic curve and to study the impact of vaccination and optimal control \cite{RachahTorres2015}. More recently, Lasekan et al.~proposed an SIRR-type delay model for Ebola transmission, with additional compartments and rates describing isolation and relapse of recovered individuals \cite{LasekanOI25}. For early COVID-19 in Italy, D’Arienzo and Coniglio estimate \(\calR_0\)-values roughly between \(2.4\) and \(3.1\) for the initial phase \cite{DArienzoConiglio2020}. Time-dependent reconstructions of \(\beta\) (and in some cases also \(\gamma\)) have been proposed to better capture changes in contact behavior and interventions: Mubayi et al.~derive analytical formulas for a time-varying transmission rate within an SIR framework and apply them to Ebola and other public-health problems \cite{Mubayi2021}, while Putra et al.\ estimate time-varying $\beta$ and $\gamma$ for COVID-19 via a Kalman-filter-based SIR state-space model \cite{EstimationKalman2022}. Rates of order \(10^{-1}\) day\(^{-1}\) are commonly used in the cited examples, though the precise values depend strongly on disease, setting, and model assumptions. Such studies also emphasize that assuming constant parameters can be too restrictive when dynamics change rapidly.

Due to the importance of SIR models in epidemiology, there is a wide range of literature on parameter identification and control. For example, \cite{OkyereDHM20} considers Ebola and investigates mathematical control of an outbreak, while \cite{KhalequeS17} tries to understand the 2014--2016 Ebola outbreak in West Africa by fitting the respective model parameters within an agent-based SIR-type framework. These studies illustrate limitations of simple mean-field descriptions of an outbreak and motivate richer temporal or structural models, cf.~\cite[Fig.\ 4]{KhalequeS17}. This limitation has motivated time-dependent SIR coefficients $\beta$, $\gamma$ \cite{Mubayi2021,EstimationKalman2022} as well as structural generalizations such as separating reported/visible from unreported/hidden infectious classes \cite{Nesteruk2025}, or extended SIR formulations more generally \cite{TraTAPC25}.

To circumvent the lack of an explicit latent period, \cite{OkyereDHM20} and many other references introduce an additional class of exposed, yet not infectious, individuals \( E \) to artificially create a delay. Others retain three compartments but add structure elsewhere; see, e.g., the SIRR-type delay model of~\cite{LasekanOI25}.  
Such delay models are usually denoted SEIR models and contain one additional equation as compared to the SIR equations we consider. 
Similarly, COVID modelers have introduced correction terms in their models to account for the fact that they could not capture dynamical behavior accurately with a simple SIR system \cite{AlQuadiB22,Alshammari2023} or resort to the SEIR model \cite{Girardi2023}; see~\cite{Abou20} for a review of compartmental COVID-19 models.

\medskip 

Within this paper, we analyze a SIR model with delay in terms of well-posedness and positivity.
In contrast to the references above, we retain the three classical compartments and place the delay directly in the incidence term, retarding \emph{both} of its factors. This keeps the
state space three-dimensional, but since the loss term of the susceptible equation is delayed as well, an individual infected at time
$t-\tau$ is still counted as susceptible until time $t$ and may be infected once more in the meantime. The usual sign criteria for delay equations therefore do not apply and non-negativity of the solution -- automatic for the classical SIR model and for delayed SEIR models in which the loss from $S$ is contemporaneous -- becomes a genuine question, which is the main object of this paper.

\Cref{sec:existence} establishes existence, uniqueness, and the regularity gained at each multiple of $\tau$. \Cref{sec:positivity} contains the main result that the solution stays positive and that the total population is bounded for \emph{every} $\tau>0$, provided
the initial population lies below $2\sqrt{\Lambda/\beta}$ and the parameters satisfy $\Lambda\beta\le4\mu^2$. The discrete counterpart, valid for every grid-aligned step size $h=\tau/m$, is part of \Cref{sec:scheme}. 
\Cref{sec:parameters} collects parameter values from the literature for the 2014 Ebola outbreak in West Africa and the early COVID-19 outbreak in Italy and relates them to these conditions, which turn out to confine $\calR_0$ to $[0,4]$. \Cref{sec:numerics} is a numerical study and illustrates that the condition on the initial population cannot be relaxed.
For the parameter condition, the numerical analysis does not yield a sharp finite-delay criterion, but the large-delay limit identifies \(\mathcal R_0=4\) as the asymptotic obstruction.
Finally, we quantify what the delay does to quantities inferred from outbreak
data. In particular, neglecting the delay and considering a fixed observed growth rate $r$ lowers the inferred $\calR_0$ by the factor $e^{r\tau}$. 
%
%
\section{Existence of Solutions and Positivity}
%
%
%
We consider a model in which a group of susceptible individuals  \( S \) becomes infectious \( I \) at time \( t \) if it has been infected at time \( t - \tau \). Infectious individuals are subsequently removed/recovered \( R \) at the constant per-capita rate \( \gamma \); in contrast to the infection, recovery is thus modeled without an additional delay. Removed/recovered individuals cannot become infectious again. Beyond this, there is a constant birth rate \( \Lambda > 0 \), death rate coefficients \( \mu_S, \mu_I, \mu_R \), and coefficients \( \beta, \gamma \). All coefficients are non-negative and the delay time \( \tau > 0 \). The model equations can be formulated as
\begin{subequations}\label{EQ:sir_delay}
\begin{align}
    \dot S(t) 
    &= \Lambda - \beta S(t - \tau) I(t - \tau) - \mu_S S(t), \label{EQ:susceptible}\\
    \dot I(t) 
    &= \beta S(t - \tau) I(t - \tau) - (\gamma + \mu_I) I(t), \label{EQ:infectious}\\
    \dot R(t) 
    &= \gamma I(t) - \mu_R R(t) \label{EQ:removed}
\end{align}
for all $t>0$ with given initial history functions
\begin{align}
    S(t) 
    = S_0(t) > 0, \qquad 
    I(t) 
    = I_0(t) > 0, \qquad 
    R(t) 
    = R_0(t) \ge 0 \label{EQ:history}
\end{align}
\end{subequations}
for all $t\in [-\tau,0]$. Throughout, $S_0$, $I_0$, and $R_0$ denote the history functions, whereas the basic reproduction number is written $\calR_0$ in calligraphic type.

The motivation of the delay term \( \beta S(t - \tau) I(t - \tau) \) comes from the mass action law describing chemical reactions. Roughly speaking, \( \beta \) is the infection `probability' if a susceptible and an infectious meet with a `probability' that scales with the product of their `densities'. One may say that this somewhat assumes a random walk within the considered population. 
The other model assumptions (constant birth rate, first-order decay rate for death and recovery) can be obtained by similar comparisons.

In the following, we first discuss the well-posedness of the model. Afterwards, we analyze under which conditions the solution stays positive over time. 
%
%
\subsection{Existence theory}
\label{sec:existence}
In order to establish the existence and uniqueness of solutions to the SIR model~\eqref{EQ:sir_delay} with a constant delay $\tau>0$, we first consider a general system of time-delay differential equations of the form
\begin{subequations}\label{eq:DDE}
    \begin{alignat}{2}
\dot{u}(t) & = f\big(t,u(t),u(t-\tau)\big),\quad &t\geq 0,\\
      u(s) & = \phi(s),\quad & -\tau\leq s\leq 0,
\end{alignat}
\end{subequations}
where $\tau>0$ is a constant delay, $f\colon [0,\infty)\times \R^n\times \R^n\rightarrow \R^n$, and $\phi\in C\big([-\tau,0],\R^n\big)$ is the initial history function.  
\begin{theorem}[Existence and uniqueness for delay equations]
\label{thm:picard} 
Let $\tau>0$ be fixed. Assume that $f\colon [0,\infty)\times \R^n\times \R^n\rightarrow \R^n$ is continuous in all its arguments and locally Lipschitz continuous w.r.t.~its second argument, uniformly for the remaining arguments in compact sets, i.e., for every compact $K\subset\R^n$ and every $T>0$ there is a constant $L=L(K,T)$ with 
\[
    \|f(t,u,v)-f(t,\tilde u,v)\| 
    \le L\,\|u-\tilde u\| 
\]
for all $t\in[0,T]$ and all $u,\tilde u, v\in K$. 
Then for every initial history function $\phi\in C([-\tau,0],\R^n)$, the delay system~\eqref{eq:DDE} admits a unique maximal solution 
\[
u\in C\big([-\tau,T_{\max}),\R^n\big)\cap C^1\big((0,T_{\max}),\R^n\big),
\]
for some $T_{\max}\in(0,\infty]$. Moreover, the solution gains one order of differentiability at each multiple of $\tau$. More precisely, provided $f$ is sufficiently smooth, $u\in C^{k}\big(((k-1)\tau,T_{\max}),\R^n\big)$ for every $k\in\mathbb N$, so only the higher-order derivatives may be discontinuous at the grid points $t = k\tau$ with $k\ge 1$. The only possible corner in $u$ (equivalently, the only possible jump of $\dot u$) occurs at $t = 0$, where the right derivative $f\big(0,\phi(0),\phi(-\tau)\big)$ need not match the slope of the history function. Moreover, if the solution remains bounded, then $T_{\max}=\infty$.
\end{theorem}
\begin{proof}
We follow the {\em method of steps} approach, which is standard in the theory of delay differential equations; cf.~\cite{Bel61} or~\cite[Ch.~3.4]{BelZ13}. 
For $t \in [0, \tau]$, the delayed term $u(t-\tau)=\phi(t-\tau)$ is a known function and, thus, equation~\eqref{eq:DDE} reduces to an ODE, namely
\[
    \dot{u}(t) 
    = \tilde f(t,\,u(t))
    := f(t,\,u(t),\, \phi(t-\tau)),\qquad 
    u(0) =\phi(0).
\]
By assumption, the right-hand side~$\tilde f$ is continuous and locally Lipschitz in the second argument. Hence, by the Picard--Lindelöf theorem, there exists a unique maximal solution. Since solutions of ODEs can only lose existence in finite time by becoming unbounded, boundedness on $[0,\tau)$ implies that the solution extends uniquely to $[0,\tau]$. The obtained solution on $[0,\tau]$ now serves as a known history function for the next interval $[\tau,2\tau]$. Here, system~\eqref{eq:DDE} again reduces to an ODE with continuous and locally Lipschitz right-hand side and, thus, admits a unique solution on $[\tau,2\tau]$. Proceeding inductively, we obtain a unique solution on $[0,k\tau]$ for every $k\in\mathbb{N}$ until the solution gets unbounded for some time~$T_{\max}$. If the solution remains bounded for all $k$, then $T_{\max}=\infty$. We refer to~\cite{Rih21} for more details. 

The regularity statement follows from the same induction step. On $[0,\tau]$, the delayed argument is the history, so $\dot u$ is continuous and $u\in C^1$. Going on, if $u\in C^{k}$ on the previous interval and $f \in C^{k}$, then $\dot u(t)=f\big(t,u(t),u(t-\tau)\big)$ is $C^{k}$ on the current interval, so $u\in C^{k+1}$ there. The resulting pattern of derivative jumps is confirmed numerically in \Cref{sec:verification}.
\end{proof}
\begin{remark}
Note that Lipschitz continuity in the delayed variable is not required, since it becomes part of the known non-autonomous forcing at each step. 
\end{remark}
\begin{corollary}\label{cor:uniq}
For any $\tau>0$, model~\eqref{EQ:sir_delay} admits a unique maximal solution $(S, I, R)$. 
\end{corollary}
\begin{proof}
Consider $u(t) := (S(t),I(t),R(t))$ and $v(t) := u(t-\tau)$. Further define the vector field $f\colon \R^3\times \R^3\rightarrow \R^3$ by 
\begin{equation} 
    f(U, V) 
    := \begin{bmatrix}
        \Lambda-\beta\, V_1 V_2 - \mu_S U_1 \\
        \beta\, V_1V_2 - (\gamma+\mu_I) U_2 \\
        \gamma U_2 - \mu_R U_3
    \end{bmatrix}.
\end{equation}
Since the model is autonomous, this vector field carries no explicit time dependence, i.e., $f(t,U,V):=f(U,V)$ in the notation of Theorem~\ref{thm:picard}. In particular, the local Lipschitz continuity w.r.t.~the second argument required there is implied by the (stronger) joint Lipschitz estimate established next.
First, we demonstrate that $f$ is Lipschitz continuous on any bounded domain. Let $K\subset\R^3$ be a bounded set and let $U,\,\widetilde{U},\, V,\, \widetilde{V}\in K$. Considering the Euclidean norm $\|\cdot\|$, we have
\[
    |x_i|
    \leq \|x\|,\qquad
    i=1,2,3,
\]
for all $x=(x_1,x_2,x_3)\in \R^{3}$. A direct computation gives
\[
    f(U,V) - f(\widetilde{U},\widetilde{V})
    = \begin{bmatrix}
         - \beta\, (V_1V_2-\widetilde{V}_1\widetilde{V}_2)-\mu_S(U_1-\widetilde{U}_1)\\
          \beta\, (V_1V_2-\widetilde{V}_1\widetilde{V}_2)-(\gamma+\mu_I)(U_2-\widetilde{U}_2)\\
          \gamma\, (U_2-\widetilde{U}_2)-\mu_R(U_3-\widetilde{U}_3)
    \end{bmatrix}.
\]
Using the identity
\[
    V_1V_2 - \widetilde{V}_1\widetilde{V}_2 
    = V_1(V_2-\widetilde{V}_2) + \widetilde{V}_2(V_1-\widetilde{V}_1)
\]
and applying the triangle inequality, we obtain
\[
    \big|V_1V_2-\widetilde{V}_1\widetilde{V}_2\big|
    \leq \big|V_1\big|\big|V_2-\widetilde{V}_2\big|+\big|\widetilde{V}_2\big|\big|V_1-\widetilde{V}_1\big|.
\]
We therefore conclude that  
\begin{align*}
    \big\| f(U,V)-f(\widetilde{U},\widetilde{V}) \big\| 
    &\leq 2\beta \Big(\big|V_1\big|\big|V_2-\widetilde{V}_2\big| + \big|\widetilde{V}_2\big|\big|V_1-\widetilde{V}_1\big|\Big) + \mu_S\big|U_1-\widetilde{U}_1\big| \\
    &\qquad +(2\gamma+\mu_I)\big|U_2-\widetilde{U}_2\big|+\mu_R\big|U_3-\widetilde{U}_3\big|\\
    &\leq 4\beta M \big\|V-\widetilde{V}\big\|+\left(2\gamma+\mu_S+\mu_I+\mu_R\right)\big\|U-\widetilde{U}\big\|\\
    &\leq \max\big(4\beta M,2\gamma+\mu_S+\mu_I+\mu_R\big)\, \big(\big\|U-\widetilde{U}\big\|+\big\|V-\widetilde{V}\big\|\big),
\end{align*}
where $M := \sup_{W\in K} \|W\|$. Since the above estimate holds for an arbitrary bounded set $K$, the mapping $f$ is locally Lipschitz continuous. Then, Theorem~\ref{thm:picard} implies that the model~\eqref{EQ:sir_delay} admits a unique maximal solution.
\end{proof}
\begin{remark}
As we will see later on, the maximal solution $(S, I, R)$ stays bounded and therefore exists for all $t \ge 0$ under the hypotheses of Theorem~\ref{thm:positivity} below.
\end{remark}
%
%
\subsection{Positivity of solutions}
\label{sec:positivity}
In the following, we show that the solution $(S, I, R)$ of model~\eqref{EQ:sir_delay} stays positive over time provided the total population 
\[
    N(t) 
    := S(t)+I(t)+R(t)
\]
initially stays below the threshold $2\sqrt{\Lambda/\beta}$, meaning that the infection term $\beta S I$ never overtakes the birth rate $\Lambda$, and $\Lambda\beta$ is bounded by four times the square of the smallest mortality rate. The threshold reflects the elementary bound $S I \le (S+I)^2/4 \le N^2/4$, which is attained when the susceptible and the infectious compartment are of equal size. Note that the second inequality requires $R \ge 0$. In the proof below this is available, since positivity is established inductively and the bound is only applied to past time points. The numerical experiment in \Cref{sec:sharpness} shows that it cannot be improved further without giving up uniformity in $\tau$. Moreover, we establish an upper bound for the total population.
\begin{theorem}[Positivity]
\label{thm:positivity}
Assume positive initial data $S_0, I_0, R_0 > 0$ on $[-\tau,0]$ as well as non-negative system parameters with $\gamma\ge 0$, $\beta,\Lambda > 0$, and $\mu := \min\{\mu_S,\mu_I,\mu_R\} > 0$. Further assume that
\[ 
    \bar N_0
    := \sup_{t\in[-\tau,0]}N(t)
    < 2\,\sqrt{\frac{\Lambda}{\beta}}
    \quad\qquad\text{and}\qquad\quad
    \Lambda \beta \le 4\mu^2 .
\]
Then, for every $\tau > 0$, the solution $(S,I,R)$ of model~\eqref{EQ:sir_delay} exists for all times and satisfies $S(t), I(t), R(t)>0$ for all $t\ge0$. Moreover, the total population stays bounded with 
\[
    N(t)
    \le \max \big\{\bar N_0,\, \Lambda / \mu\big\}
\]
for all $t\ge 0$, with $\limsup_{t\to\infty} N(t) \le \Lambda/\mu$.
\end{theorem}
\begin{proof}
Assume one of the variables $S, I, R$ loses its positivity at some time point. Then there exists a first instant $t^*>0$ such that $S(t^*)I(t^*)R(t^*)=0$ and $S(t)>0$, $I(t)>0$, $R(t)>0$, for all $t\in[-\tau,t^*)$. Depending on $t^*$, we consider different cases. 

\paragraph
{\bf Case 1: $t^*\leq\tau$. }
In this case, we have $t^*-\tau\leq 0$, so the delayed values come exclusively from the history functions.
\begin{itemize}
    \item[] {\bf Case 1.1: $S(t^*)=0$.}  
    This means that $t^*$ is the first zero of $S$. Since $S_0, I_0 \ge 0$ and $S_0 + I_0 \le N$, the arithmetic-geometric mean inequality gives $S_0 I_0 \le (S_0+I_0)^2/4 \le N^2/4$. Hence, by assumption,
    \[
    	\beta S_0(t^*-\tau)I_0(t^*-\tau)
    	\le \frac{\beta}{4}\, N(t^*-\tau)N(t^*-\tau)
    	\le \frac{\beta}{4}\, \bar N^2_0
    	< \Lambda.
    \]
    Hence, from equation~\eqref{EQ:susceptible} and the fact that $S(t^*)=0$, we get 
    \begin{align*}
        \dot{S}(t^*) 
        = \Lambda - \beta S(t^*-\tau)I(t^*-\tau) - \mu_S S(t^*)
        = \Lambda - \beta S_0(t^*-\tau)I_0(t^*-\tau)
        > 0.
    \end{align*}
    This means $S$ is increasing at $t^*$, but $S(t^*)=0$. This contradicts $t^*$ being the first zero. Hence, $S$ stays positive on $[0,\tau]$. 
    %
    \item[] {\bf Case 1.2: $I(t^*)=0$. } 
    In this case, $t^*$ is the first zero of $I$ and $I(t)>0$ for all $t\in[-\tau,t^*)$. From equation~\eqref{EQ:infectious}, $I(t^*)=0$, and the positivity of $S$, $I$ on $[-\tau,0]$, we conclude that 
    \[
	    \dot{I}(t^*) = \beta\, S(t^*-\tau)I(t^*-\tau)>0.
    \]
    Hence, $I$ is increasing at $t^*$ while $I(t^*) = 0$. This gives again a contradiction such that $I$ stays positive on $[0,\tau]$. 
	%
    \item[]  {\bf Case 1.3: $R(t^*)= 0$. }
    Now $t^*$ is the first zero of $R$. We may assume $I(t^*)>0$, since otherwise $I(t^*)=0$ and Case~1.2 already yields a contradiction. From this, equation~\eqref{EQ:removed}, and $R(t^*)=0$, we get $\dot{R}(t^*) = \gamma\, I(t^*)\ge0$. If $\gamma>0$, this is strictly positive, giving the same contradiction as before. If $\gamma=0$, then~\eqref{EQ:removed} reads $\dot R = -\mu_R R$ and $R(t)=R_0(0)\,e^{-\mu_R t}>0$ follows directly.
\end{itemize}

\noindent
Hence, $S$, $I$, and $R$ remain positive on $[0,\tau]$. 

\paragraph
{\bf Case 2: $t^* > \tau$. } In this case, $t^* \in (k\tau, (k+1)\tau]$ for some integer $k \ge 1$ and $S, I, R$ are positive for all $t\le k\tau$. With this, we can show that the total population satisfies
\begin{align}
\label{eq:totalPop}
	\dot{N}(t) 
	= \dot{S}(t)+\dot{I}(t)+\dot{R}(t)
	= \Lambda-\mu_SS(t)-\mu_II(t)-\mu_RR(t)
	\leq \Lambda-\mu N(t)
\end{align}
on $((k-1)\tau, k\tau]$ with $\mu=\min\{\mu_S,\mu_I,\mu_R\}$.
We now show that 
\[
	\bar N_{k-1}
	:= \sup_{t\le (k-1)\tau} N(t)
	< 2\, \sqrt{\frac{\Lambda}{\beta}}
\]
implies the same bound for $\bar N_{k}$ for every $\tau > 0$.
Multiplying both sides of~\eqref{eq:totalPop} by the integrating factor $e^{\mu t}$, we obtain the differential equation $\ddt\big(N(t)e^{\mu t}\big)\leq \Lambda e^{\mu t}$. Integrating this from $(k-1)\tau$ to $t\le k\tau$ and dividing by $e^{\mu t}$, we get
\[
	N(t)
	\le \frac{\Lambda}{\mu} + e^{\mu(k-1)\tau - \mu t} \Big( N((k-1)\tau) - \frac{\Lambda}{\mu} \Big).
\]
If the term in the bracket is non-negative, then 
\[
	N(t)
	\le \frac{\Lambda}{\mu} + e^{\mu(k-1)\tau - \mu t} \Big( N((k-1)\tau) - \frac{\Lambda}{\mu} \Big)
	\le \frac{\Lambda}{\mu} + \Big( N((k-1)\tau) - \frac{\Lambda}{\mu} \Big)
	\le \bar N_{k-1}. 
\]
Hence, $\bar N_{k} = \sup_{t\le k\tau} N(t) \le \bar N_{k-1}$. Otherwise, if the mentioned term is negative, we conclude 
\[
	N(t)
	\le \frac{\Lambda}{\mu} + e^{\mu(k-1)\tau - \mu t} \Big( N((k-1)\tau) - \frac{\Lambda}{\mu} \Big)
	< \frac{\Lambda}{\mu},
\]
since the exponential factor is positive. 
Combining the two cases, we have $N(t) \le \max\{\bar N_{k-1},\, \Lambda/\mu\}$ for all $t \in ((k-1)\tau, k\tau]$. This directly yields the recursion
\[
	\bar N_k
	\le \max\Big\{ \bar N_{k-1},\, \frac{\Lambda}{\mu} \Big\}.
\]
Iterating it down to $k=0$ gives the claimed bound on $N$ for every $\tau > 0$. By the assumptions $\bar N_0 < 2\sqrt{\Lambda/\beta}$ and $\Lambda/\mu \le 2\sqrt{\Lambda/\beta}$, the right-hand side is at most $2\sqrt{\Lambda/\beta}$. In fact, we have the strict inequality $\bar N_k < 2\sqrt{\Lambda/\beta}$.
Indeed, if $\Lambda/\mu < 2\sqrt{\Lambda/\beta}$, both entries of the maximum are strictly below $2\sqrt{\Lambda/\beta}$. If instead $\Lambda/\mu = 2\sqrt{\Lambda/\beta}$, then $\bar N_0 < \Lambda/\mu$, so the non-negative-bracket case (which requires $N((k-1)\tau) \ge \Lambda/\mu$) never occurs, and the negative-bracket case keeps $N(t) < \Lambda/\mu$ throughout. Since $N$ is continuous and the supremum is attained on the compact interval, $\bar N_k < \Lambda/\mu = 2\sqrt{\Lambda/\beta}$.
Now we can proceed as in the first case and distinguish which part of the solution turns zero. 
\begin{itemize}
    \item[] {\bf{Case 2.1:} $S(t^*)=0$.} 
    Since $S, I, R$ are positive for $t\le k\tau$ and $t^*-\tau \in ((k-1)\tau, k\tau]$, we conclude $S(t^*-\tau) + I(t^*-\tau) \le N(t^*-\tau) \le \bar N_{k}$. Applying once more the arithmetic-geometric mean inequality $S I \le (S+I)^2/4$ and the strict bound established above, we get
    \[
        S(t^*-\tau)\,I(t^*-\tau) 
        \le \frac{N(t^*-\tau)^2}{4} 
        \le \frac{\bar N_{k}^2}{4} 
        < \Lambda/\beta.
    \]
    Together with equation~\eqref{EQ:susceptible} we conclude
    \begin{equation}\label{eq:dotS}
        \dot{S}(t^*) 
        = \Lambda - \beta\, S(t^*-\tau)I(t^*-\tau)
        > \Lambda - \beta\, \frac{\Lambda}{\beta}
        = 0.
    \end{equation}
    Hence, $S$ is increasing at $t^*$ but $S(t^*)=0$, which contradicts $t^*$ being the first zero. Hence, $S$ stays positive. 
    %
    \item[] {{\bf Case 2.2:} $I(t^*)=0$. } 
    As before, $t^*$ is the first zero of $I$. By an argument analogous to Case~1.2, we have $\dot{I}(t^*)>0$, again leading to a contradiction. 

    \item[] {\textbf{Case 2.3:} $R(t^*)=0$. }
    Now $t^*$ is the first zero of $R$. As in Case~1.3 we may assume $I(t^*)>0$. If $\gamma>0$, then equation~\eqref{EQ:removed} and $I(t^*)>0$ give $\dot R(t^*) = \gamma\, I(t^*) > 0$, the same contradiction as before. 
    If $\gamma=0$, then $R$ never vanishes as already shown in Case~1.3.
\end{itemize}
Hence, $S$, $I$, and $R$ remain positive throughout the time interval.

Finally, the population bound follows from the above estimates. Recall $N(t) \le \max\{\bar N_0,\, \Lambda/\mu\}$ for all $t \ge 0$. Moreover, since the solution is non-negative for all times, the differential inequality $\dot N(t) \le \Lambda - \mu N(t)$ from~\eqref{eq:totalPop} holds for all $t > 0$ and Gr\"onwall's inequality gives $N(t) \le \Lambda/\mu + e^{-\mu t}\big(N(0) - \Lambda/\mu\big)$. Therefore, $\limsup_{t\to\infty} N(t) \le \Lambda/\mu$.
\end{proof}
After proving positivity of the SIR model~\eqref{EQ:sir_delay}, we are interested in a numerical scheme which retains this property. 
%
%
\subsection{Discrete positivity of the implicit Euler method}
\label{sec:scheme}
We apply the implicit Euler scheme with constant step size $h = \tau/m$ for some positive integer $m\in \N$, so that the delay falls on the grid and the retarded values need no interpolation. This results in the scheme
\begin{subequations}
\label{eq:scheme}
\begin{align}
	S^{n+1}
	&= S^n + h\Lambda - h \beta S^{n+1-m} I^{n+1-m} - h\mu_S S^{n+1}, \\
	I^{n+1}
	&= I^n + h\beta S^{n+1-m} I^{n+1-m} - h (\gamma + \mu_I) I^{n+1}, \\
	R^{n+1}
	&= R^n + h \gamma I^{n+1} - h \mu_R R^{n+1}
\end{align}
\end{subequations}
or, in matrix form,
\[
	\begin{bmatrix}
		1 + h\mu_S & & \\
		& 1 + h\gamma + h\mu_I & \\
		& -h\gamma & 1 + h\mu_R
	\end{bmatrix}
	\begin{bmatrix} S^{n+1} \\ I^{n+1} \\ R^{n+1} \end{bmatrix}
	= \begin{bmatrix}
		S^n + h\Lambda - h \beta S^{n+1-m} I^{n+1-m} \\
		I^n + h\beta S^{n+1-m} I^{n+1-m} \\
		R^n
	\end{bmatrix}.
\]
Since $h=\tau/m$, the retarded grid points satisfy $t_{n+1-m} = t_{n+1}-\tau$, so~\eqref{eq:scheme} is precisely the implicit Euler discretization of the ODE obtained by the method of steps. The system matrix is lower triangular with positive diagonal and a single non-positive off-diagonal entry. Hence, it is a nonsingular M-matrix for every $h>0$, so that its inverse is entrywise non-negative. Positivity of the new iterate is therefore guaranteed by positivity of the right-hand side, of which only the first entry can change sign. This observation yields a discrete analogue of
\Cref{thm:positivity} \emph{without any restriction on $m$}.
\begin{theorem}[Discrete positivity]
\label{thm:discretePositivity}
Let $h=\tau/m$ for an arbitrary $m\in\N$ and let the discrete history satisfy $S^j, I^j > 0$ and $R^j \ge 0$ for $-m \le j \le 0$ with $\bar N_0 := \max_{-m\le j\le 0} N^j$ where $N^j := S^j + I^j + R^j$. Assume the hypotheses of \Cref{thm:positivity}. Then, without any further restriction on $h$, the iterates of~\eqref{eq:scheme} satisfy
\[
    S^n > 0, \qquad I^n > 0, \qquad R^n \ge 0, \qquad
    N^n \le \max\Big\{\bar N_0,\, \frac{\Lambda}{\mu}\Big\}
\]
for all $n \ge 0$, together with the decay estimate
$N^n \le \Lambda/\mu + (1+h\mu)^{-n}\big(\bar N_0 - \Lambda/\mu\big)_+$.
\end{theorem}
\begin{proof}
We argue by mathematical induction and assume that $S^j, I^j > 0$, $R^j \ge 0$ and $N^j \le B := \max\{\bar N_0, \Lambda/\mu\}$ hold for all $j \le n$. By hypothesis this is true on the discrete history. Further note that $B \le 2\sqrt{\Lambda/\beta}$ by the assumptions of \Cref{thm:positivity}.

Since $m\ge1$, the retarded index obeys $-m \le n+1-m \le n$ and is thus covered by the induction hypothesis. Hence,
\[
    S^{n+1-m} I^{n+1-m} 
    \le \tfrac14\, \big(S^{n+1-m}+I^{n+1-m}\big)^2 
    \le \tfrac14\, \big(N^{n+1-m}\big)^2 
    \le \tfrac14 B^2 
    \le \Lambda/\beta,
\]
so that $h\beta S^{n+1-m} I^{n+1-m} \le h\Lambda$ and, consequently,
\[
    S^{n+1}
    = \frac{S^n + h\Lambda - h\beta S^{n+1-m} I^{n+1-m}}{1+h\mu_S}
    \ge \frac{S^n}{1+h\mu_S}
    > 0 .
\]
The numerator of $I^{n+1} = (I^n + h\beta S^{n+1-m}I^{n+1-m})/(1+h\gamma+h\mu_I)$
is a sum of positive and non-negative terms, so $I^{n+1}>0$, and
$R^{n+1} = (R^n + h\gamma I^{n+1})/(1+h\mu_R) \ge 0$ follows because the
triangular solve determines $I^{n+1}$ before $R^{n+1}$. In contrast to the
continuous proof, the case $\gamma = 0$ needs no separate treatment.

For the population bound, we add up the equations of~\eqref{eq:scheme}. The contributions $\mp h\beta S^{n+1-m}I^{n+1-m}$ and $\mp h\gamma I^{n+1}$ cancel
exactly, which leaves the discrete mass balance
\[
    N^{n+1} + h\big(\mu_S S^{n+1} + \mu_I I^{n+1} + \mu_R R^{n+1}\big)
    = N^n + h\Lambda .
\]
Using non-negativity and $\mu = \min\{\mu_S,\mu_I,\mu_R\}$ we obtain
$N^{n+1}(1+h\mu) \le N^n + h\Lambda$, i.e.,
\[
    N^{n+1}
    \le \frac{1}{1+h\mu}\, N^n + \frac{h\mu}{1+h\mu}\, \frac{\Lambda}{\mu} ,
\]
a convex combination of $N^n$ and $\Lambda/\mu$. Therefore
$N^{n+1} \le \max\{N^n, \Lambda/\mu\} \le B$, which closes the induction. Iterating the same inequality gives $N^n - \Lambda/\mu \le (1+h\mu)^{-n}\big(N^0 - \Lambda/\mu\big)$. Together with $N^0 \le \bar N_0$, this yields the stated decay estimate. Note that neither step involves a condition on $h$.
\end{proof}
\begin{remark}
\Cref{thm:discretePositivity} is the discrete counterpart of the fact that the delay imposes no additional step-size restriction beyond the grid alignment $h=\tau/m$ that the scheme requires in any case. The only mechanism by which positivity can be lost is the first component of the right-hand side, which is controlled (uniformly in $h$) by \Cref{thm:positivity}. This is a genuine property of the implicit treatment of the linear terms. If, for instance, the trapezoidal rule is used instead, the explicit contributions $-\tfrac h2 \mu_S S^n$ and $-\tfrac h2 \beta S^{n-m}I^{n-m}$ reappear in the numerator and positivity holds only under a step-size condition.
\end{remark}
%
%
\section[Parameter Values from the Literature]{Parameter Values from the Literature}
\label{sec:parameters}
In this section, we assemble values from the literature for the parameters of model~\eqref{EQ:sir_delay} and relate them to the positivity conditions of
\Cref{thm:positivity}. For this, we consider the two running examples, which already appear in the introduction: the 2014 Ebola outbreak in West Africa and the early phase of the COVID-19 outbreak in Italy. Throughout, $S$, $I$, and $R$ are understood as population \emph{densities} (fractions of the total population), so that the disease-free state satisfies $N = 1$ under the balanced demography assumed below. All rates are expressed in units of $\text{day}^{-1}$. We further assume balanced demography, i.e.,  
\[
    \mu 
    := \min\{\mu_S,\mu_I,\mu_R\}
    = \mu_S = \mu_R = \Lambda,
\]
so that the disease-free equilibrium is $S^* = \Lambda/\mu_S = 1$ and $\Lambda/\mu = 1$. With this normalization, the basic reproduction number reads
\[
    \calR_0
    = \frac{\beta\, S^*}{\gamma + \mu_I}
    = \frac{\beta}{\gamma + \mu_I}.
\]
%
%
\subsection{Delay time and rates}
\label{sec:rates}

The distinctive parameter of model~\eqref{EQ:sir_delay} is the delay $\tau$. It models the time from infection to the onset of infectiousness, i.e., a \emph{latent} period. This need not coincide with the incubation period, the time from infection to symptom onset, although for diseases in which infectiousness begins around symptom onset the two are close. 
For the Ebola virus disease, however, the two quantities must be kept apart. The WHO Ebola Response Team reports an incubation period broadly distributed between $2$ and $21$ days with a mean of roughly eleven days~\cite{WHOEbola2014}, while Vel\'asquez et al.~analyse the timing of infection, disease onset and infectiousness separately~\cite{VelasquezEtAl2015}. We are not
aware of a directly estimated mean latent period for this outbreak. Since Ebola transmission is generally associated with symptomatic cases, a latent period of the same order as the incubation period is plausible and we use $\tau = 10$~days as an illustrative modeling choice of the right order of magnitude rather than as an estimated quantity. 
For COVID-19, Lauer et al.~estimate a median incubation period of about
$5.1$~days~\cite{LauerEtAl2020}, while Xin et al.~estimate a mean latent period of about $5.5$~days~\cite{XinEtAl2022}. We use $\tau = 5$~days, again as a representative value. Notably, the delay enters neither the equilibria nor the positivity and boundedness result of \Cref{thm:positivity}, which hold \emph{for every} $\tau > 0$.

For Ebola, Rachah and Torres calibrate a daily-time SIR model to WHO data with a transmission rate $\beta = 0.2$ and a removal rate of $0.1\,\text{day}^{-1}$, i.e., a mean infectious period of $10$~days~\cite{RachahTorres2015}. Since our model separates recovery $\gamma$ from disease-induced mortality $\mu_I$, we split this removal rate according to the observed case-fatality ratio of about $70\%$~\cite{WHOEbola2014}. Under the assumption
of competing constant hazards, the case-fatality ratio equals $\mu_I/(\gamma+\mu_I)$, so that
\[
    \mu_I 
    = 0.70\cdot 0.1\,\text{day}^{-1} 
    = 0.07\,\text{day}^{-1}, \qquad
    \gamma 
    = 0.30\cdot 0.1\,\text{day}^{-1} 
    = 0.03\,\text{day}^{-1}.
\]
Neither value is reported as such by either source; both are derived here. Note that only the sum $\gamma + \mu_I$ enters $\calR_0$, so this split does not affect the reproduction number.

For COVID-19, the construction runs in the opposite direction. D'Arienzo and Coniglio report $\calR_0$-values between $2.4$ and $3.1$ for the initial Italian phase~\cite{DArienzoConiglio2020} but do not report a transmission rate. We \emph{assume} a total removal rate $\gamma+\mu_I \approx 0.13\,\text{day}^{-1}$, corresponding to an infectious period of about $7.7$~days. For this, we \emph{derive}
\[
    \beta 
    = \calR_0\,(\gamma+\mu_I) 
    \approx 3.1 \cdot 0.13\,\text{day}^{-1} 
    \approx 0.4\,\text{day}^{-1},
\]
using the upper end of the reported range. Splitting the removal rate by an assumed infection-fatality ratio of about $0.5\%$ under the same competing-hazards convention gives 
\[
    \mu_I 
    \approx 6\cdot 10^{-4}\,\text{day}^{-1}, \qquad
    \gamma 
    \approx 0.13\,\text{day}^{-1}.
\]
The infectious period and the infection-fatality ratio are author-chosen illustrative values. We are not aware of a single source that reports both together with the $\calR_0$ range above, and the reader should treat them as assumptions rather than estimates.

Finally, the natural mortality rates are modeling assumptions rather than fitted or cited quantities. We use $\mu = 3.3\cdot 10^{-5}\,\text{day}^{-1}$ for Italy, the reciprocal of a life expectancy of about $83$~years, and $\mu = 2.7\cdot 10^{-5}\,\text{day}^{-1}$ for West Africa. The latter is an assumed crude mortality hazard of about $1\%$ per year and corresponds to a reciprocal lifetime of roughly $100$~years and is therefore \emph{not} derived from West-African life expectancy, which is considerably shorter. The reason is that $\mu_S$ is a per-capita death rate. In a young and growing population, as in West Africa, the crude death rate is much smaller than the reciprocal life expectancy, since most individuals belong to age groups with low mortality. Nothing in what follows is sensitive to this choice: on the epidemic time scale $\mu_S\tau\approx10^{-4}$ and under the balanced-demography convention $\Lambda=\mu_S$, we have $S^* = 1$. Hence, the reproduction number $\calR_0 = \beta/(\gamma+\mu_I)$ does not depend on $\mu_S$ at all. The resulting parameter sets are summarized in \Cref{tab:params}.

\begin{table}[htbp]
    \centering
    \footnotesize
    \begin{tabular}{@{}l|ll|ll@{}}
        \toprule
        Parameter & Ebola & COVID-19 & Type & Source / derivation \\
        \midrule
        $\tau$                & $10$ (range $2$--$21$) & $5$
            & illustrative       & \cite{VelasquezEtAl2015,WHOEbola2014}; \\
        & & & & \cite{LauerEtAl2020,XinEtAl2022} \\
        $\gamma+\mu_I$        & $0.1$                  & $0.1306$
            & reported; assumed  & \cite{RachahTorres2015}; \Cref{sec:rates} \\
        $\beta$               & $0.2$                  & $0.4$
            & reported; derived  & \cite{RachahTorres2015}; \Cref{sec:rates} \\
        $\gamma$              & $0.03$                 & $0.13$
            & derived            & \Cref{sec:rates} \\
        $\mu_I$               & $0.07$                 & $6\cdot 10^{-4}$
            & derived            & \Cref{sec:rates} \\
        $\mu_S = \mu_R = \mu$ & $2.7\cdot 10^{-5}$    & $3.3\cdot 10^{-5}$
            & assumed            & \Cref{sec:rates} \\
        $\Lambda$             & $2.7\cdot 10^{-5}$    & $3.3\cdot 10^{-5}$
            & assumed            & $= \mu$ (balanced) \\
        \midrule
        $\calR_0$             & $2.0$                  & $\approx 3.06$
            & derived            & $\beta/(\gamma+\mu_I)$ \\
        \bottomrule
    \end{tabular}
    \caption{Parameter sets based on the literature for model~\eqref{EQ:sir_delay} in units of $\text{day}^{-1}$ (rates) and days ($\tau$) for two representative outbreaks: the 2014 Ebola outbreak in West Africa and the early COVID-19 outbreak in Italy. Solutions $S,I,R$ are normalized as densities, so that $S^* = \Lambda/\mu_S = 1$ and $\calR_0 = \beta/(\gamma+\mu_I)$. The type column
    distinguishes values reported directly by the cited source, values derived here from a source quantity under a stated modeling assumption, and values assumed by the authors.}    
    \label{tab:params}
\end{table}

Two caveats belong with the table. First, its transmission rates originate from delay-free calibrations, i.e., $\beta=0.2$ was fitted to an SIR model without a delay and $\beta=0.4$ was reconstructed from an $\calR_0$ likewise estimated without one. They should therefore not be read as self-consistent estimates for model~\eqref{EQ:sir_delay}. Inserting $\beta=0.4$ and $\tau=5$ into the delay model reproduces only about half the growth rate actually observed in Italy, as quantified in \Cref{sec:realdata}. Second, the rounding
$\gamma=0.13$ together with $\mu_I=6\cdot 10^{-4}$ gives $\gamma+\mu_I = 0.1306$, which is the value used in all computations.

Further note that both sets are super-critical, namely $\calR_0 = 2.0$ for Ebola and $\calR_0 \approx 3.06$ for COVID-19. 
%
%
\subsection{Relation to the positivity conditions}
It is instructive to test these parameter sets against the hypotheses of
\Cref{thm:positivity}, namely $\bar N_0 < 2\sqrt{\Lambda/\beta}$ and
$\Lambda/\mu \le 2\sqrt{\Lambda/\beta}$. Recall that the second condition is equivalent to $\beta\, \Lambda \le 4\mu^2$ stated in the theorem. Hence, at the disease-free state $S^* = \Lambda/\mu_S$, we obtain with these assumptions 
\[
    \calR_0
    = \frac{\beta\, S^*}{\gamma + \mu_I}
    = \frac{\beta\, \Lambda}{\mu_S\, (\gamma + \mu_I)}
    \le \frac{4\mu}{\gamma + \mu_I}
    \le 4.
\]
This means that the sufficient conditions confine $\calR_0$ to the interval $[0,4]$. Hence, super-critical parameter sets with $\calR_0 > 1$ are admissible; see \Cref{exp:superCritical} below. 
The value $4$ is sharp in the sense that it cannot be lowered. We will show in \Cref{sec:sharpness} that it is indeed attained in the degenerate case $\gamma=0$, $\mu_S=\mu_I=\mu$. Note, however, that the condition $\calR_0\le4$ itself does \emph{not} appear to be sufficient for positivity at
finite delay; see \Cref{sec:delayrole}. 

Unfortunately, the realistic sets remain far outside the admissible parameter range. For the two sets in \Cref{tab:params}, one finds $2\sqrt{\Lambda/\beta} = 2\sqrt{2.7\cdot 10^{-5}/0.2} \approx 0.023$ (Ebola) and $2\sqrt{\Lambda/\beta} \approx 0.018$ (COVID-19), whereas
$\Lambda/\mu = 1$ and $\bar N_0 \approx 1$. Hence, both conditions are violated by a factor of more than forty.
Note that this is not a contradiction, since the conditions are only \emph{sufficient} for the delayed mass-action term $\beta\, S(t-\tau) I(t-\tau)$ never to overtake the birth rate $\Lambda$ and drive $S$ negative. To confirm that the hypotheses are non-vacuous, consider the following example. 
\begin{example}[sub-critical]
\label{exp:subCritical}
Consider the (dimensionless) admissible parameter set
\[
    \Lambda = 1, \qquad
    \mu_S = \mu_I = \mu_R = 0.9, \qquad
    \beta = 0.8, \qquad
    \gamma = 0.3, \qquad
    \tau > 0 \ \text{arbitrary}
\]
with a history function satisfying $\bar N_0 = 1.05$. Here, $S^* = \Lambda/\mu_S \approx 1.11$ and
\[
    2\, \sqrt{\frac{\Lambda}{\beta}} 
    = 2\, \sqrt{1.25} 
    \approx 2.236, \qquad
    \frac{\Lambda}{\mu} 
    = \frac{1}{0.9} 
    \approx 1.111 
    \le 2.236, \qquad
    \bar N_0 
    = 1.05 
    < 2.236.
\]
Hence, both conditions of \Cref{thm:positivity} hold and the solution stays positive and bounded for every $\tau > 0$. This particular regime happens to be sub-critical as
\[
    \calR_0
    = \beta S^*/(\gamma + \mu_I)
    \approx 0.8 \cdot 1.11/1.2
    \approx 0.74
    < 1,
\]
but this is no longer a consequence of the hypotheses. 
\end{example}
\begin{example}[super-critical]
\label{exp:superCritical}
Setting
\[
    \Lambda = 1, \qquad
    \mu_S = \mu_I = \mu_R = 1, \qquad
    \beta = 3.6, \qquad
    \gamma = 0.1, \qquad
    \tau > 0 \ \text{arbitrary}
\]
with a history satisfying $\bar N_0 = 1$ gives $2\sqrt{\Lambda/\beta} = 2\sqrt{1/3.6} \approx 1.054$, so that $\Lambda/\mu = 1 \le 1.054$ and $\bar N_0 = 1 < 1.054$, while $\Lambda\beta = 3.6 \le 4\mu^2 = 4$. Therefore, both hypotheses hold and the solution stays positive with $N(t) \le 1$ for every $\tau > 0$ and yet
\[
    \calR_0
    = \frac{\beta\, S^*}{\gamma + \mu_I}
    = \frac{3.6}{1.1}
    \approx 3.27
    > 1.
\]
\end{example}
The required balance $\beta \le 4\mu^2/\Lambda$ still forces a high relative mortality, which underlines that guaranteed positivity in the sense of \Cref{thm:positivity} and realistic outbreak dynamics occupy largely disjoint parameter regimes. Moreover, the numerical study of \Cref{sec:numerics} indicates that no improvement of the hypotheses can close the gap entirely. Indeed, for the COVID-19 set of \Cref{tab:params} the computed solution leaves the non-negative orthant, so positivity appears to fail there outright; see \Cref{sec:delayrole}.
%
%
\section{Numerical Study of the Delay Model}
\label{sec:numerics}
This section serves four main purposes:
\begin{itemize}[itemsep=-0.1em]
    \item verify convergence and positivity of the implicit Euler scheme~\eqref{eq:scheme},  
    \item quantify how much the sufficient conditions of \Cref{thm:positivity} give away, 
    \item study the effect of the delay on the behaviour of the solution, and
    \item show what the delay does to quantities that are routinely inferred from outbreak data.
\end{itemize}
All computations are carried out with Python code that has been co-written by Anthropic's Claude and can be found in \url{https://github.com/AndreasRupp/sir-delay/}.
%
%
\subsection{Verification of convergence and positivity}
\label{sec:verification}

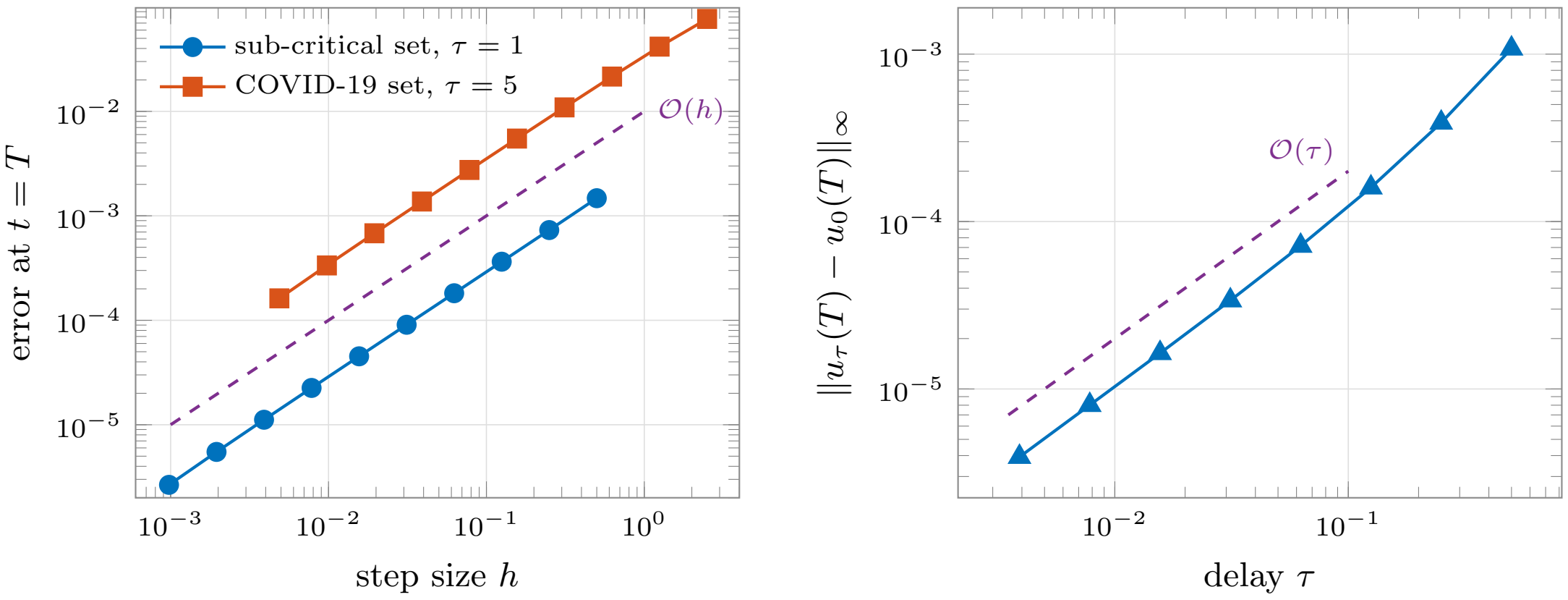
\begin{figure}
	\centering
\begin{tikzpicture}
\begin{groupplot}[
    group style={group size=2 by 1, horizontal sep=2.0cm},
    sirbase, xmode=log, ymode=log,
]
\nextgroupplot[
    xlabel={step size $h$}, 
    ylabel={error at $t=T$},
    xmin = 6e-4,
    xmax = 4,
    ymin = 2e-6,
    ymax = 0.098,
    legend pos=north west,
]
\addplot[color=mycolor4, mark=*, mark size=2.2pt]
    table[x=h, y=error] {pics/data/exp0_convergence_academic.dat};
\addlegendentry{sub-critical set, $\tau=1$}
\addplot[color=mycolor1, mark=square*, mark size=2.2pt]
    table[x=h, y=error] {pics/data/exp0_convergence_covid.dat};
\addlegendentry{COVID-19 set, $\tau=5$}
\addplot[sirTheory, domain=1e-3:1, samples=2, forget plot] {0.01*x};
\node[font=\scriptsize, anchor=west, mycolor5] at (axis cs:1,1e-2) {$\mathcal{O}(h)$};

\nextgroupplot[
    xlabel={delay $\tau$}, 
    ylabel={$\|u_\tau(T)-u_0(T)\|_\infty$},
    legend pos=north west,
]
\addplot[color=mycolor4, mark=triangle*, mark size=2.8pt]
    table[x=tau, y=error] {pics/data/exp4a_taulimit.dat};
\addplot[sirTheory, domain=3.5e-3:0.1, samples=2, forget plot] {2e-3*x};
\node[font=\scriptsize, anchor=south east, mycolor5] at (axis cs:0.1,1.8e-4)
    {$\mathcal{O}(\tau)$};
\end{groupplot}
\end{tikzpicture}
	\caption{Left: verification of first-order convergence showing the error at $t=T$ against the step size~$h$. Right: distance to the solution of the delay-free model as $\tau\to0$.}
	\label{fig:verification}
\end{figure}

The first experiment is a convergence study. For this, we use a reference
solution computed with $h=\tau/2^{14}$ and time horizon $T=10$ (sub-critical admissible set), resp.~$T=60$ (COVID-19 set). \Cref{fig:verification} (left) shows the error at the final time, indicating a rate of $1.02$ and, hence, clean first-order for both data sets. 
At this point, it is worth mentioning that no order reduction occurs despite the derivative jumps at multiples of $\tau$. Recall that the solution is only $C^1$ on $(0,T_{\max})$ and $C^2$ beyond $t=\tau$.

We also verify \Cref{thm:discretePositivity}. For this, we consider the sub-critical parameter set of \Cref{exp:subCritical} with four delays $\tau\in\{0.5,1,5,20\}$ and $T=200$. The grid-aligned step sizes range from $h=\tau$ down to $h=\tau/1024$. The smallest value attained by any component is $\expZeroMinSIR$, whereas the largest total population is $\expZeroMaxN$, which equals the predicted bound. Hence, neither positivity nor the upper bound are ever violated, including the extreme case of a single step per delay interval.

Finally, we address the limiting process~$\tau\to0$. For this, we compare the delay solution with the classical model, which corresponds to the case $\tau=0$. \Cref{fig:verification} (right) shows an observed order of
$\expFourTauRate$ in $\tau$. Measuring the jumps of the derivatives of $I$ at
$t=j\tau$ confirms the retarded smoothing of \Cref{thm:picard} for the
\emph{nonlinear} delay term: the jump of the first derivative drops from
$5.2\cdot10^{-2}$ at $t=0$ to $\expFourJumpOne$ at $t=\tau$, while the second
derivative still jumps by $\expFourJumpTwo$ there and becomes continuous only at $t=2\tau$.
%
\subsection{Sharpness of positivity conditions}
\label{sec:sharpness}
The hypotheses of \Cref{thm:positivity} are uniform in $\tau$ and in the way the initial mass is distributed over the three compartments. Hence, they cannot be sharp for any individual configuration. Meaningful questions are whether they are attained in the worst case and how much the remaining slack amounts to. To answer them, we fix $\Lambda=1$, $\mu_S=\mu_I=\mu_R=0.9$, and $\gamma=0.3$. Moreover, we consider constant histories with prescribed $\bar N_0$ and determine by bisection the largest $\bar N_0$ for which the computed solution still remains non-negative.

\paragraph{The history condition is attained.} 
The threshold $\bar N_0 < 2\sqrt{\Lambda/\beta}$ rests on the bound $S I \le N^2/4$, which is attained when $S = I = N/2$. That the dynamics really realize this worst case is not obvious, but one half of the statement can be settled outright. On the first delay interval a constant history is frozen, so $S$ solves the linear equation $\dot S = \Lambda - \beta S_0 I_0 - \mu_S S$ and decays towards $S_\infty := (\Lambda - \beta S_0 I_0)/\mu_S$. If $\beta S_0 I_0 > \Lambda$, that level is negative and $S$ reaches zero at the finite time
\[
    \frac{1}{\mu_S}\,\log\frac{S_0 - S_\infty}{-S_\infty},
\]
meaning that positivity fails for every $\tau$ exceeding that value. Hence, $\beta S_0 I_0 \le \Lambda$ is \emph{necessary} for a criterion uniform in $\tau$ and at the worst-case split $S_0 = I_0 = \bar N_0/2$ this is exactly the condition of \Cref{thm:positivity}. 

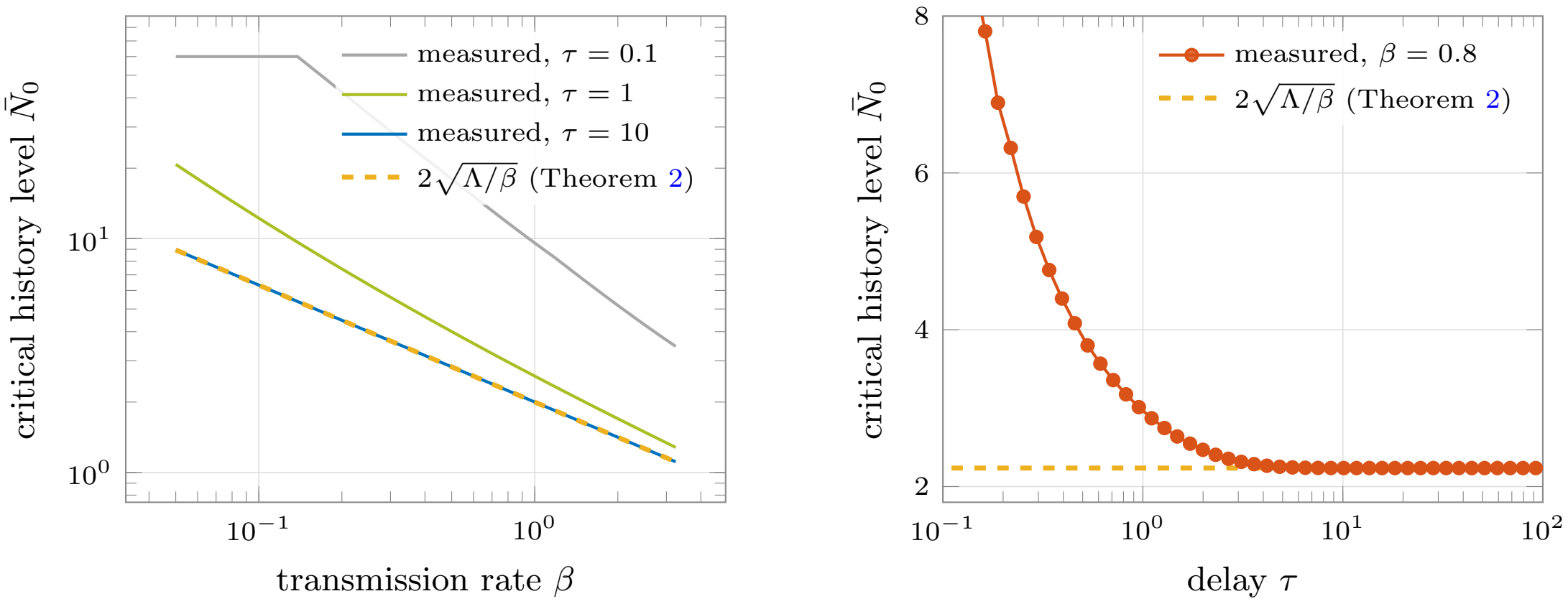
\begin{figure}
	\centering
\begin{tikzpicture}
\begin{groupplot}[
    group style={group size=2 by 1, horizontal sep=2.0cm},
    sirbase, xmode=log, ymode=log,
]
\nextgroupplot[
    xlabel={transmission rate $\beta$},
    ylabel={critical history level $\bar N_0$},
    legend pos=north east,
    legend style={fill=white, fill opacity=0.85, text opacity=1},
]
\addplot[color=mycolor0]  table[x=beta, y=crit0p1] {pics/data/exp1b_boundary.dat};
\addlegendentry{measured, $\tau=0.1$}
\addplot[color=mycolor3]  table[x=beta, y=crit1]   {pics/data/exp1b_boundary.dat};
\addlegendentry{measured, $\tau=1$}
\addplot[color=mycolor4]  table[x=beta, y=crit10]  {pics/data/exp1b_boundary.dat};
\addlegendentry{measured, $\tau=10$}
\addplot[sirSharp]   table[x=beta, y=thm]   {pics/data/exp1b_boundary.dat};
\addlegendentry{$2\sqrt{\Lambda/\beta}$ (\Cref{thm:positivity})}

\nextgroupplot[
    xlabel={delay $\tau$}, 
    ylabel={critical history level $\bar N_0$},
    ymode=normal,
    xmin=0.1,
    xmax=100,
    ymin=1.8, 
    ymax=8, 
    legend pos=north east,
    legend style={fill=white, fill opacity=0.85, text opacity=1},
]
\addplot[color=mycolor1, mark=*, mark size=1.5pt]
    table[x=tau, y=crit]  {pics/data/exp1d_tau.dat};
\addlegendentry{measured, $\beta=0.8$}
\addplot[sirSharp]  table[x=tau, y=thm] {pics/data/exp1d_tau.dat};
\addlegendentry{$2\sqrt{\Lambda/\beta}$ (\Cref{thm:positivity})}
\end{groupplot}
\end{tikzpicture}
	\caption{Sharpness of the history condition. Left: measured critical history level $\bar N_0$ against $\beta$ for three delays, together with the threshold $2\sqrt{\Lambda/\beta}$ of \Cref{thm:positivity}. Right: the same threshold as a function of $\tau$ at $\beta=0.8$. 
    }
	\label{fig:sharpness}
\end{figure}

\Cref{fig:sharpness} confirms these considerations. The measured boundary decreases monotonically in $\tau$ and settles at $2\sqrt{\Lambda/\beta}$. It cannot be relaxed uniformly in \( \tau \). The same figure also shows what that uniformity costs: at $\tau = 0.1$ the true
threshold exceeds the theoretical one by up to a factor
$\expOneSmallTauRatioMax$, so for short delays the hypotheses are very
conservative. Repeating the sweep with a realistic history split
($90\%$ susceptible, $5\%$ infectious) instead of the worst case moves the measured
boundary onto the corresponding prediction $\beta S_0 I_0 = \Lambda$ with a median
relative deviation of $\expOneSplitErrReal\%$, though up to $\expOneSplitMaxReal\%$ near the
upper end of the admissible $\beta$-range, confirming that it is the uniformity over
histories, and not a deficiency of the estimate, that separates the two. 

\paragraph{The balance condition is not redundant.} 
One might hope that a small initial population alone suffices to ensure positivity. To see that this is \emph{not} the case, we fix $\Lambda=1$, $\mu_S=\mu_I=\mu_R=0.9$, $\gamma=0.3$, and $\tau=1$. Scanning constant histories whose level $\bar N_0$ ranges over $[10^{-6},1]$ with the split $(0.90,0.05,0.05)$, we find
numerically that for $\beta > \expOneBetaCrit$ positivity is lost at \emph{every} history level tested. This happens because the population first climbs to its asymptotic level $\Lambda/\mu$ and the outbreak that then takes off drives $S\,I$ above $\Lambda/\beta$ regardless of where it started. Indeed, a smaller initial prevalence lets $S$ recover further before the outbreak and therefore produces a \emph{larger} overshoot, so the set of admissible histories is not even nested in this regime. The second hypothesis of \Cref{thm:positivity} is a sufficient condition against this failure mode. Here it requires $\beta\le3.24$, whereas positivity is actually lost only from $\beta\approx4.9$.

\paragraph{The large-delay limit is the logistic map.} 
The second hypothesis is attained only in a degenerate case, as the following formal large-delay argument shows. We now consider a formal large-delay argument, i.e., we suppose that $\tau$ is so large that each delay interval equilibrates before the next retarded value is felt. Then the linear parts of~\eqref{EQ:susceptible} and~\eqref{EQ:infectious} contract at rates $\mu_S$ and $\gamma+\mu_I$, respectively, so the error made by this approximation is of order $e^{-\min\{\mu_S,\,\gamma+\mu_I\}\tau}$. Freezing the retarded term at its interval-end value and writing $S^k$, $I^k$ for the values at the end of the $k$-th interval (with the index as a superscript, as for the iterates of~\eqref{eq:scheme} and to avoid confusion with the history functions $S_0, I_0$) gives
\[
    S^{k+1} 
    = \frac{\Lambda - \beta S^k I^k}{\mu_S},
    \qquad
    I^{k+1} 
    = \frac{\beta S^k I^k}{\gamma + \mu_I} .
\]
Introducing $\varphi^k := \beta S^k I^k/\Lambda$ turns this into
\[
    \varphi^{k+1}
    = \beta\, \frac{1 - \varphi^k}{\mu_S}\, \Lambda\, \frac{\varphi^k}{\gamma + \mu_I}
    = \frac{\beta\Lambda}{\mu_S(\gamma+\mu_I)}\, \varphi^k\, (1-\varphi^k)
    = \calR_0\, \varphi^k\, (1-\varphi^k),
\]
the logistic map with parameter $\calR_0$. Since \(S^{k+1}=\Lambda(1-\varphi^k)/\mu_S\) and \(I^{k+1}=\Lambda\varphi^k/(\gamma+\mu_I)\), both components of the limiting recursion are nonnegative if and only if \(0\leq\varphi^k\leq1\). The map \(\varphi\mapsto\mathcal R_0\varphi(1-\varphi)\) sends \([0,1]\) into itself if and only if \(\mathcal R_0\leq4\), since its maximum on this interval is \(\mathcal R_0/4\), attained at \(\varphi=1/2\). 
For $\calR_0>4$, the orbit escapes for generic, though not for every, initial value, since a Cantor set of exceptional points remains trapped. The constant $4$ of \Cref{thm:positivity}, which arises there from the inequality $SI\le N^2/4$, is thus the logistic-map constant. Since $\mu\le\mu_S$ and $\mu \le \mu_I \le \gamma+\mu_I$, the hypothesis $\Lambda\beta\le4\mu^2$ of \Cref{thm:positivity} implies $\calR_0 = \Lambda\beta/(\mu_S(\gamma+\mu_I)) \le 4$, with equivalence precisely in the degenerate case $\gamma=0$, $\mu_S=\mu_I=\mu$. Only there the hypothesis reaches the asymptotic obstruction.
%
\subsection{Effect of the delay}
\label{sec:delayrole}
The delay enters neither the equilibria nor the reproduction number, so a
comparison across $\tau$ at otherwise identical parameters isolates its effect. We use the Ebola set of \Cref{tab:params}, whose solutions remain
non-negative for all delays considered, with a seed $I_0 = 10^{-6}$.

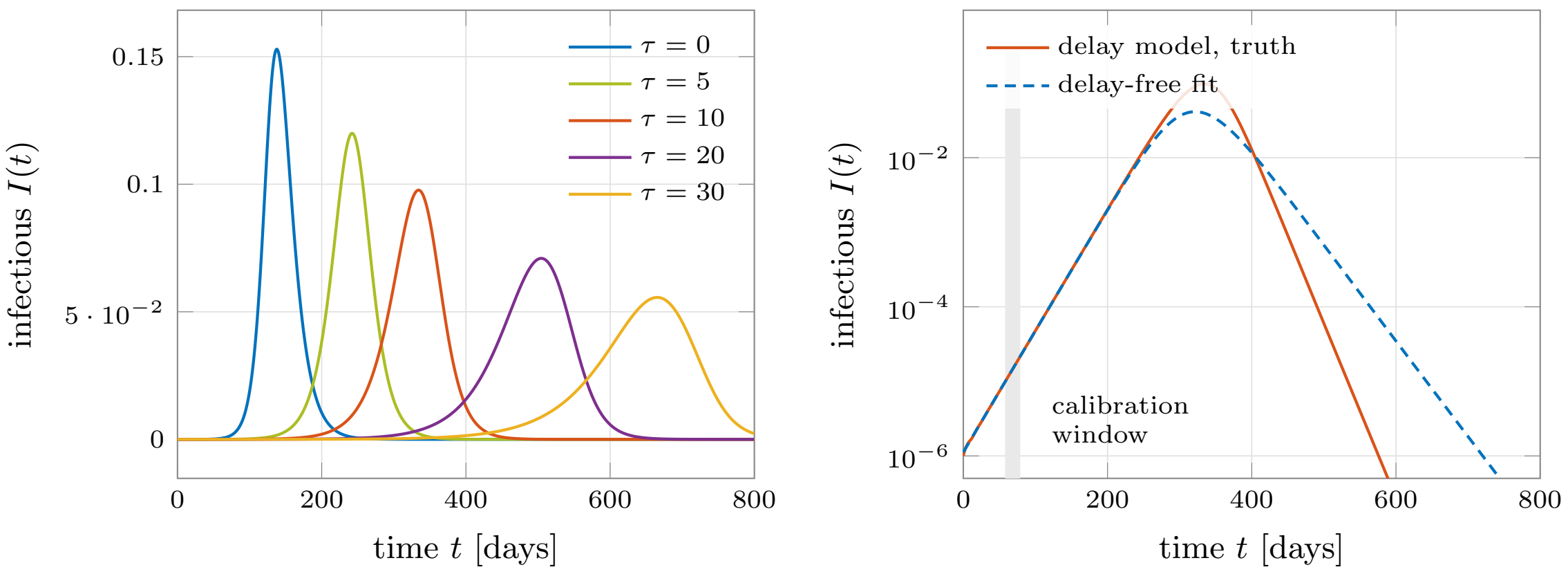
\begin{figure}
	\centering
\begin{tikzpicture}
\begin{groupplot}[
    group style={group size=2 by 1, horizontal sep=2.0cm},
    sirbase,
]
\nextgroupplot[
    xlabel={time $t$ [days]}, ylabel={infectious $I(t)$},
    xmin=0, xmax=800, legend pos=north east,
]
\addplot[color=mycolor4] table[x=t, y=I0]  {pics/data/exp2a_delays.dat};
\addlegendentry{$\tau=0$}
\addplot[color=mycolor3] table[x=t, y=I5]  {pics/data/exp2a_delays.dat};
\addlegendentry{$\tau=5$}
\addplot[color=mycolor1] table[x=t, y=I10] {pics/data/exp2a_delays.dat};
\addlegendentry{$\tau=10$}
\addplot[color=mycolor5] table[x=t, y=I20] {pics/data/exp2a_delays.dat};
\addlegendentry{$\tau=20$}
\addplot[color=mycolor2] table[x=t, y=I30] {pics/data/exp2a_delays.dat};
\addlegendentry{$\tau=30$}

\nextgroupplot[
    xlabel={time $t$ [days]}, ylabel={infectious $I(t)$}, ymode=log,
    xmin=0, xmax=800, ymin=5e-7, ymax=0.95, legend pos=north west,
    legend style={fill=white, fill opacity=0.85, text opacity=1},
]
\addplot[draw=none, fill=mycolor0!25, forget plot] coordinates
    {(\expTwoWinLo,1e-7) (\expTwoWinHi,1e-7) (\expTwoWinHi,0.3) (\expTwoWinLo,0.3)}
    \closedcycle;
\addplot[color=mycolor1] table[x=t, y=Itrue]  {pics/data/exp2b_mismatch.dat};
\addlegendentry{delay model, truth}
\addplot[color=mycolor4, densely dashed]
    table[x=t, y=Inaive] {pics/data/exp2b_mismatch.dat};
\addlegendentry{delay-free fit}
\node[font=\scriptsize, anchor=south west, align=left]
    at (axis cs:105,1e-6) {calibration\\ window};
\end{groupplot}
\end{tikzpicture}
	\caption{Effect of the delay at fixed $\calR_0 = 2.0$ (Ebola set of \Cref{tab:params}). Left: prevalence for several delays. Right: a delay-free model calibrated on the shaded window to data generated with $\tau=10$, showing an excellent early fit but a bad forecast.
    }
	\label{fig:delaymatters}
\end{figure}

\paragraph{Transients.} 
Although $\calR_0 = 2.0$ is fixed throughout, increasing $\tau$ from $0$ to $30$ days lowers the early growth rate from $\expTwoRateZero$ to $\expTwoRateThirty$ per day. One can further observe that the peak of infections is delayed by $\expTwoPeakShift$ days and lowered by $\expTwoPeakDrop\%$ (\Cref{fig:delaymatters}, left). The measured growth rates agree with the dominant root of the characteristic equation
\begin{equation}
\label{eq:charEq}
    r + \gamma + \mu_I 
    = \beta\, S^* e^{-r\tau}
\end{equation}
up to a relative deviation of less than one percent. Since the left-hand side minus the right-hand side is strictly increasing in $r$, \eqref{eq:charEq} has exactly one real root $r^*$ and it is also the rightmost root of the full characteristic function: if $z = x+\textup i y$ satisfies $z + g = \beta S^* e^{-z\tau}$ with $x \ge r^*$, then 
\[
    x+g 
    \le |z+g| 
    = \beta\, S^* e^{-x\tau} 
    \le \beta S^* e^{-r^*\tau} 
    = r^*+g 
    \le x+g,
\] 
so equality holds throughout, forcing $y=0$ and $x=r^*$. The early growth is therefore a clean exponential.

\paragraph{Calibration.} 
The practically relevant consequence is not that the
curves differ but that a delay-free model calibrated to early data of a delayed outbreak fits that data essentially perfectly and then forecasts badly. To see this, we treat the $\tau=10$ run as ground truth and fit a delay-free model with free transmission rate and free seeding to the first three weeks after detection. The maximum relative error on the calibration window is \( 3.8 \times 10^{-5} \) although the recovered reproduction number is $\expTwoFitRZero$ instead of $2.0$, an under-estimate of $\expTwoFitRZeroBias\%$. The forecast under-predicts the peak prevalence by $\expTwoPeakPrevErr\%$ and the attack size by $\expTwoAttackErr\%$ (\Cref{fig:delaymatters}, right). The bias is not accidental and can be explained by equation~\eqref{eq:charEq}. Reproducing an observed growth rate $r$ requires a transmission rate larger by $e^{r\tau}$ when the delay is present, so the two calibrations differ by exactly that factor. 

\begin{figure}
	\centering
\begin{tikzpicture}
\begin{groupplot}[
    group style={group size=2 by 1, horizontal sep=2.0cm},
    sirbase,
]
\nextgroupplot[
    xlabel={delay $\tau$ [days]}, ylabel={$\min_t S(t)$},
    xmin=0, xmax=40, legend pos=north west,
    legend style={fill=white, fill opacity=0.85, text opacity=1},
]
\addplot[color=mycolor3, line width=1.5pt] table[x=tau, y=minS_ebola] {pics/data/exp2c_positivity.dat};
\addlegendentry{Ebola set (\Cref{tab:params})}
\addplot[color=mycolor1, line width=1.5pt] table[x=tau, y=minS_covid] {pics/data/exp2c_positivity.dat};
\addlegendentry{COVID-19 set (\Cref{tab:params})}
\addplot[black, line width=0.4pt, forget plot] coordinates {(0,0) (40,0)};

\nextgroupplot[
    xlabel={time $t$}, ylabel={infectious $I(t)$},
    xmin=300, xmax=360, ymin=0.51, ymax=0.76,
    legend pos=north east, legend columns=4,
    legend style={fill=white, fill opacity=0.85, text opacity=1,
                  /tikz/every even column/.append style={column sep=4pt}},
]
\addplot[color=mycolor4, line width=1.4pt] table[x=t, y=I0]
    {pics/data/exp2d_hopf.dat};
\addlegendentry{$\tau=0$\ }
\addplot[color=mycolor3, line width=1.4pt] table[x=t, y=I3] {pics/data/exp2d_hopf.dat};
\addlegendentry{$\tau=3$\ }
\addplot[color=mycolor1, line width=1.4pt] table[x=t, y=I4] {pics/data/exp2d_hopf.dat};
\addlegendentry{$\tau=4$}
\end{groupplot}
\end{tikzpicture}
	\caption{Left: minimum of $S$ over the whole run against the delay for the two sets of \Cref{tab:params}; negative values indicate loss of positivity. Right: delay-induced oscillations for the super-critical set of \Cref{sec:parameters}, which satisfies the hypotheses of \Cref{thm:positivity}. The delay in the left panel is given in days, whereas time and delay in the right panel are dimensionless.
    }
	\label{fig:posreal}
\end{figure}
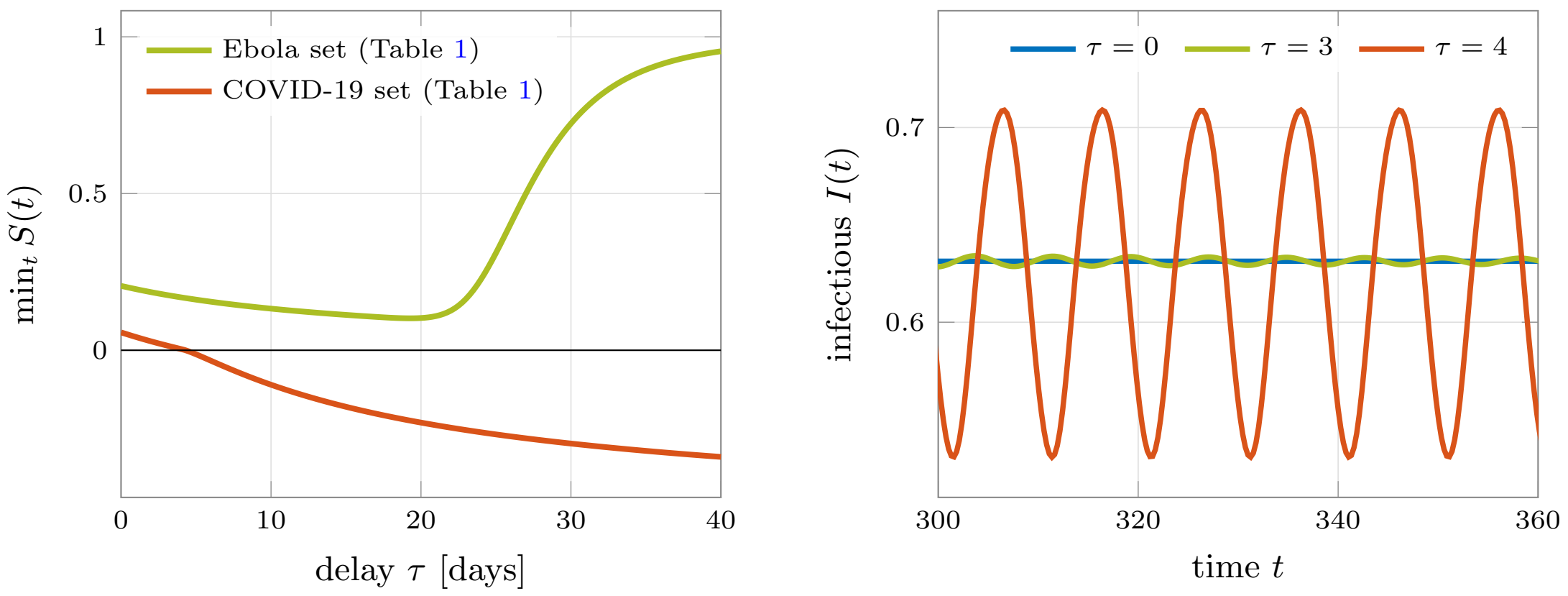

\paragraph{Positivity at realistic parameters.} 
Recall that both sets of \Cref{tab:params} violate the hypotheses of \Cref{thm:positivity}, so nothing is guaranteed. Still, we observe different behaviours in terms of positivity; see \Cref{fig:posreal}, left. The Ebola set retains non-negative solutions for every delay tested. For the COVID-19 set, positivity is lost for $\tau \gtrsim \expTwoCovidTauLo$ days, so in particular at the literature value $\tau=5$ used in \Cref{tab:params}. 
This observation is independent of the used step size~$h$ and, hence, robust numerical evidence, though not a proof that it is the continuous model rather than the discretization that loses positivity. On that basis, it confirms the observation announced at the end of \Cref{sec:parameters}: for the COVID-19 set, positivity appears to fail genuinely, so no improvement of the hypotheses of \Cref{thm:positivity} can cover this realistic parameter set.

\paragraph{Oscillations.} 
Delays can also produce a behaviour that the delay-free model cannot exhibit at all. Linearizing~\eqref{EQ:sir_delay} at the endemic
equilibrium and setting $g:=\gamma+\mu_I$ and $a := \beta I^* = \mu_S(\calR_0-1)$ gives the characteristic equation
\[
    z^2 + (g+\mu_S)\, z + \mu_S g
    + e^{-z\tau}\big[(a-g)\, z + g\,(a-\mu_S)\big] 
    = 0,
\]
which for $\tau=0$ reduces to $z^2 + (\mu_S+a)z + ga = 0$, whose roots both have negative real part. Hence, without delay, sustained oscillations are impossible and the endemic state is approached at worst through damped oscillations. 
To illustrate the effect of the delay, we consider the super-critical parameter set from \Cref{exp:superCritical}, which satisfies the hypotheses of \Cref{thm:positivity} and, hence, maintains positivity and the population bound $N(t)\le1$. The resulting oscillations for larger delays are presented in \Cref{fig:posreal}, right. 

%
\subsection{Parameters inferred from outbreak data}
\label{sec:realdata}
We finally ask what the delay does to parameters that are estimated from data.
Again two series are used: the Italian national COVID-19 record published by the
Dipartimento della Protezione Civile~\cite{ProtezioneCivile2020}, daily from
24~February 2020, and the cumulative Ebola case counts for Liberia compiled from World Health Organization and ministry situation reports~\cite{Rivers2014}.

\paragraph{Growth rates.} 
Using the data of~\cite{ProtezioneCivile2020}, we estimate
the early Italian growth rate by ordinary least squares on the logarithm of the raw, unsmoothed daily new-case count \texttt{nuovi\_positivi}, over six windows that all end on the day of the national lockdown, 9~March 2020, and start on 24, 25, 26, 27, 28, or 29~February 2020. The six estimates are $0.196$, $0.220$, $0.215$, $0.189$, $0.199$, and $0.201$ per day, so we report the median $r = \expThreeRItaly$ per day and quote $[\expThreeRItalyLo, \expThreeRItalyHi]$ as the spread over the choice of window. Using the data of~\cite{Rivers2014}, the same procedure applied to the logarithm of the cumulative Liberian case count over the $23$ non-missing observations from 22~June through 31~August 2014 (selected by the filtering window 20~June to 3~September) gives $r = \expThreeRLiberia$ per day, a doubling time of about fifteen days. The compilation
of situation reports carries known inconsistencies in the Liberian series, so this regression is intended as a simple illustrative estimate rather than a definitive one. The growth rates (and every reproduction number derived from
them) are ours and not reported by the cited data sources.

\paragraph{Reproduction numbers.} 
The infectiousness profile of model~\eqref{EQ:sir_delay} relative to the time of infection vanishes for $\tau$ days and then decays at rate $g = \gamma+\mu_I$, so the generation interval is a shifted exponential with mean $\tau + 1/g$. Consequently,
\[
    \calR_0^{\text{delay}}
    = \Big(1 + \frac{r}{g}\Big)\, e^{r\tau},
    \qquad
    \calR_0^{\text{ODE}}
    = 1 + \frac{r}{g},
\]
so that for this fixed-delay model, at a fixed observed growth rate $r$ and a fixed removal rate $g$, neglecting the delay lowers the inferred $\calR_0$ by the factor~$e^{r\tau}$. This is the standard generation-interval effect~\cite{WallingaLipsitch2007}. For Italy, the delay-free estimate is $\calR_0 = \expThreeCovidRode$, comfortably inside the range reported in~\cite{DArienzoConiglio2020}, whereas the delay model with $\tau=5$ requires $\calR_0 = \expThreeCovidRdelay$, larger by a factor of $\expThreeCovidFactor$. 
For Ebola with $\tau=10$, the corresponding values are
$\expThreeEbolaRode$ and $\expThreeEbolaRdelay$. 

We can now quantify the caveat stated below \Cref{tab:params}. The transmission rates of \Cref{tab:params} are taken from the literature, where
they were calibrated \emph{without} a delay. Inserting $\beta=0.4$ and $\tau=5$ into~\eqref{eq:charEq} yields $r = \expThreeRtable$ per day, only about half the observed $\expThreeRItaly$, so the tabulated value is not consistent with the model it is used in. The delay-consistent value implied by the Italian data is $\beta = \expThreeBetaDelay$. We keep the tabulated values in \Cref{tab:params} but caution that $\beta$ and $\calR_0$  should be read as delay-free estimates.

\paragraph{How the parameters are fitted.} 
Before turning to the intervention, we state the estimation procedure in full. The observable is the reported daily incidence \texttt{nuovi\_positivi}, divided by the resident population and smoothed with a centred seven-day mean (the window is normalized by the number of contributing days, so the three values at each end are means over a shorter window). The model counterpart is the infection term $\beta\,S(t-\tau)I(t-\tau)$, i.e., the flux into the infectious compartment. The history
on $[-\tau,0]$ is obtained by extrapolating the observed prevalence and removed counts backwards from 24~February 2020 at the growth rate $r$ estimated above. $S$ is set to $1-I-R$. With the parameters stated in \Cref{tab:params}, the free parameters are the two transmission levels $\beta_1$ and $\beta_2$ of a piecewise-constant
\[
    \beta(t)
    = \begin{cases} 
        \beta_1 & \text{for } t < t_0, \\
        \beta_2 & \text{for } t \ge t_0.
    \end{cases}
\]
For a given change point $t_0$, these two values are determined by minimizing the expression $\sum_j \big(\log y^{\text{mod}}(t_j) - \log y^{\text{obs}}(t_j)\big)^2$ over the days $t_j = 0,\dots,70$, with a trust-region least-squares method applied to $(\log\beta_1,\log\beta_2)$, which enforces positivity and puts the pre-peak and post-peak parts of the curve on a comparable footing. The change point itself is not optimized jointly but scanned on a one-day grid over $t_0\in[4,40]$, since the residual is only piecewise smooth in $t_0$.

\paragraph{When does a fitted model place the intervention?} 
A time-dependent transmission rate can enter model~\eqref{EQ:sir_delay} in several ways. We choose to consider 
\[
    \dot I(t) = \beta(t-\tau)\, S(t-\tau)I(t-\tau) - g\,I(t),
\]
i.e., the change in $\beta$ effects $I$ only after time $\tau$. 
The delay-free fit places the change at day $\expThreeTzeroOde$ and attributes a $\expThreeRedOde\%$ reduction in $\beta$, from $\expThreeBetaOdeOne$ to $0.11$. The delay model, on the other hand, places the switch at day $\expThreeTzeroDelay$ and attributes a $\expThreeRedDelay\%$ reduction, from $\expThreeBetaDelayOne$ to $0.10$. The actual lockdown was on day $\expThreeLockDay$. Modeling the delay thus makes the same data imply a considerably more effective intervention.

\begin{figure}
	\centering
\begin{tikzpicture}
\begin{groupplot}[
    sirbase,
    width=0.7\textwidth,
]
\nextgroupplot[
    xlabel={days after 24 February 2020}, ylabel={daily incidence [density]},
    ymode=log, xmin=0, xmax=70, ymin=8e-7, ymax=6e-4,
    legend columns=2,
    legend style={at={(0.5,-0.2)}, anchor=north,
                  /tikz/every even column/.append style={column sep=10pt}},
]
\addplot[sirSharp, forget plot, mycolor5] coordinates {(14,8e-7) (14,6e-4)};
\addplot[sirData, mark=pentagon*, mark size=1.5pt]
    table[x=day, y=data] {pics/data/exp3c_fits.dat};
\addlegendentry{reported (7-day mean)}
\addlegendimage{empty legend}
\addlegendentry{}
\addplot[color=mycolor4, line width=1.7pt, densely dashed]
    table[x=day, y=ode] {pics/data/exp3c_fits.dat};
\addlegendentry{no delay, $t_0=\expThreeTzeroOde$}
\addplot[color=mycolor4, line width=0.9pt, mark=square*, mark size=1.2pt]
    table[x=day, y=ode_avg] {pics/data/exp3c_fits.dat};
\addlegendentry{no delay, 7-day mean}
\addplot[color=mycolor1, line width=1.7pt]
    table[x=day, y=delay] {pics/data/exp3c_fits.dat};
\addlegendentry{delay, fitted $t_0$}
\addplot[color=mycolor1, line width=0.9pt, mark=*, mark size=1.3pt]
    table[x=day, y=delay_avg] {pics/data/exp3c_fits.dat};
\addlegendentry{delay, fitted $t_0$, 7-day mean}
\addplot[color=mycolor3, line width=1.7pt, densely dashdotted]
    table[x=day, y=lock] {pics/data/exp3c_fits.dat};
\addlegendentry{delay, $t_0$ = lockdown}
\addplot[color=mycolor3, line width=0.9pt, mark=triangle*, mark size=1.3pt]
    table[x=day, y=lock_avg] {pics/data/exp3c_fits.dat};
\addlegendentry{delay, $t_0$ = lockdown, 7-day mean}
\node[font=\scriptsize, mycolor5, anchor=south west, rotate=90] at (axis cs:17.3,9e-7)  {lockdown, 9 Mar};

\end{groupplot}
\end{tikzpicture}
	\caption{Reported Italian daily incidence (seven-day mean) and the
	piecewise-constant $\beta$ fits. The dash-dotted curve pins the change point to the lockdown. Thick curves show the model incidence, which is what the fits compare with the smoothed data. Thin curves with markers show the same centred seven-day mean as for the data, applied to the model incidence. It smooths the jump at the change point.
    }
	\label{fig:changepoint}
\end{figure}
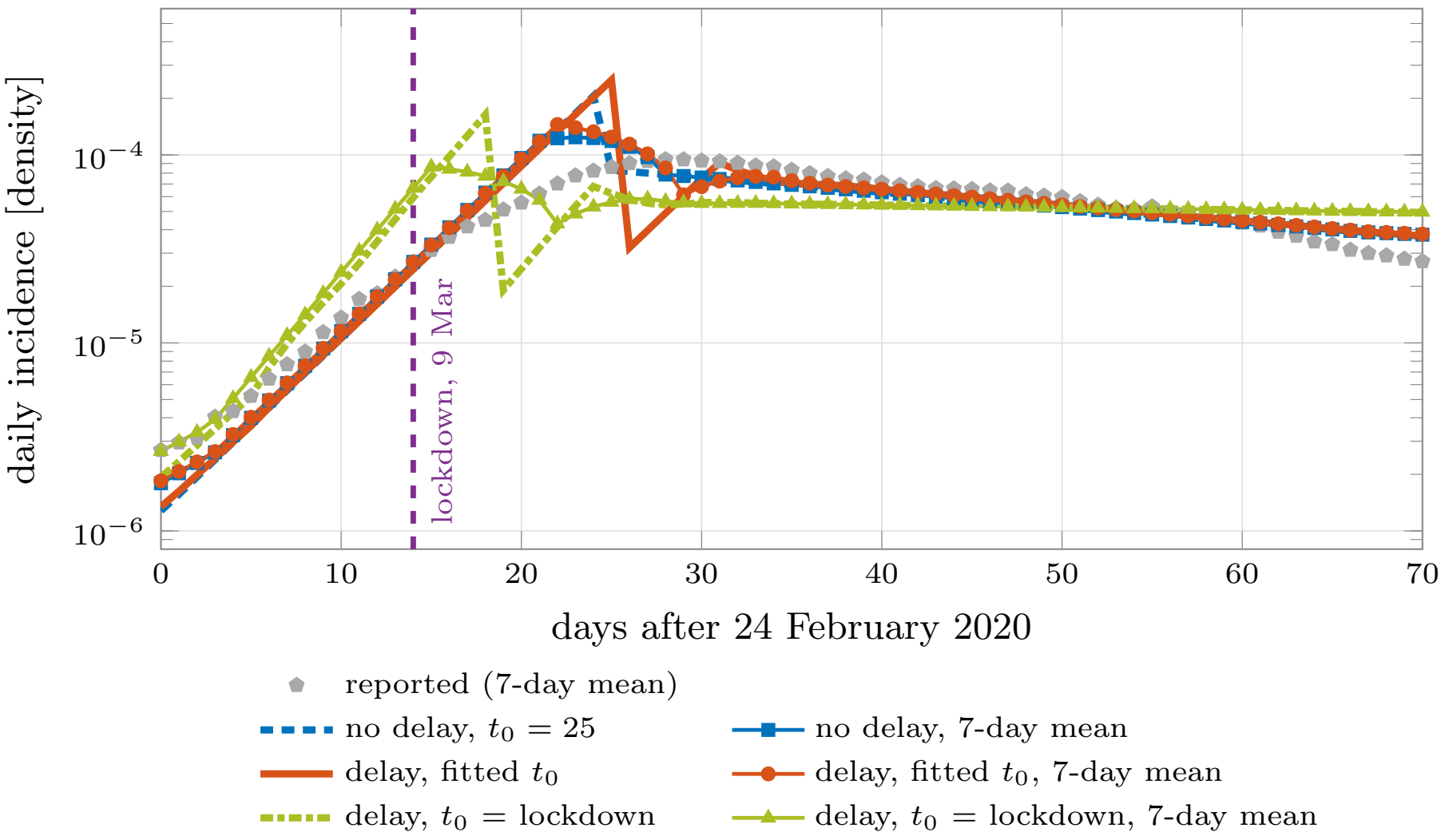

\Cref{fig:changepoint} shows the fits against the data. The root-mean-square error on the logarithm is $\expThreeRmseOde$ without a delay and $\expThreeRmseDelay$ with delay. The mean log-residual is $\expThreeBias$, so neither fit is systematically biased. The conspicuous spike at the change point is not a numerical artefact but a structural feature of a piecewise-constant transmission rate. To see this, note that a jump in $\beta$ makes the incidence itself jump, namely by the factor $\beta_2/\beta_1$. Minimizing squared \emph{log}-residuals then centres that jump on the data, leaving the curve a factor $\expThreeAbove$ above the observations just before the change point and a factor $\expThreeBelow$ below just after. The apparent overshoot is therefore one side of a two-sided straddle, not a tendency to over-predict.

\paragraph{Pinning the change point to the lockdown.} 
It is natural to ask what happens if $t_0$ is not fitted at all but set to the date of the lockdown, which is where a change in contact behaviour should occur. In this model with $t_0 = \expThreeLockDay$, a contact reduction on that day reaches the incidence only $\tau$ days later. The fit then gives $\beta_1 = \expThreeLockBetaOne$ and $\beta_2 = \expThreeLockBetaTwo$, a reduction of $\expThreeLockRedDelay\%$, against $\expThreeLockRedOde\%$ for the delay-free model constrained in the same way. 

The constrained fit is, however, distinctly worse: its residual is $\expThreeLockSse$ against $8.9$ when $t_0$ is free and it turns over on day $\expThreeLockPeak$ whereas the reported incidence keeps rising until day $\expThreeDataPeak$. Allowing in addition an observation lag between infection and reporting does not repair this. The best lag is only
$\expThreeLagBest$ days, with residual $\expThreeLagSse$, and forcing the peak into place spoils the early growth phase. The reason is that the observed growth rate declined \emph{gradually}, from about $0.18$ per day around day~10 to $0.03$ per day by day~26, a bend that began before the lockdown and continued for two weeks after it. No instantaneous switch, at any date and with any lag, reproduces it. The single-change-point description is therefore the weak part of this analysis and the fitted $t_0$ should not be read as an estimate of the intervention date.

This experiment exposes the limitation of the model: a transmission rate restricted to two constant levels forces a discontinuous incidence where the data turn over smoothly and no choice of $\beta_1,\beta_2,t_0$ can avoid it. A smoother $\beta$ would remove the jump at the cost of no longer isolating a single change point. The inferred effect sizes should be read with that in mind.

%
%
\section{Conclusion and Outlook}
\label{sec:conclusion}
We have analyzed an SIR model in which both factors in the incidence term are evaluated at a fixed time delay. This change in the loss term makes non-negativity non-trivial, since the sign of $\Lambda-\beta S(t-\tau)I(t-\tau)$ is not determined by the state at time $t$. 
The main result, namely \Cref{thm:positivity}, gives two conditions for positivity: one on the initial population and another on the parameters. Moreover, the implicit Euler scheme inherits this result verbatim for every grid-aligned step size $h=\tau/m$ as shown in \Cref{thm:discretePositivity}. Numerical experiments confirm this result down to a single step per delay interval.

The presented computations indicate how much the two conditions give away. First, the bound $\bar N_0 < 2 \sqrt{\Lambda/\beta}$ is attained. Hence, it cannot be relaxed further without giving up uniformity in $\tau$. Nevertheless, the condition is very conservative for short delays. Second, the parameter condition is sharp in the limit only in a degenerate setting. More precisely, a formal argument shows that the model with $\tau\to\infty$ reduces to the logistic map with parameter $\calR_0$, leading to the upper bound $\calR_0 \le 4$ for the reproduction number. For the two considered real-world data sets, we have seen that the hypotheses of \Cref{thm:positivity} are violated. Indeed, the COVID-19 example shows solutions which leave the non-negative orthant. 
We have further studied how the delay materially changes what is inferred from data. For this model, at a fixed observed growth rate, the delay-free calibration lowers the inferred $\calR_0$ by the factor $e^{r\tau}$, which for the early Italian COVID-19 data is about $2.7$. Moreover, it attributes a markedly weaker effect to the lockdown.  

Three directions remain open. First, and most concretely, the interval between the proved sufficient condition $\Lambda\beta \le 4\mu^2$ and the conjectured obstruction $\Lambda\beta \le 4\mu_S(\gamma+\mu_I)$ should be narrowed. The latter should also be established rigorously, since $\calR_0\le4$ is not sufficient at finite delay. Any sharp criterion must involve $\tau$. 
Second, all conditions obtained here are uniform in $\tau$ and are therefore necessarily pessimistic in the epidemic regime $\mu_S\tau \ll 1$, which is precisely the regime of the realistic parameter sets. Considering tailored criteria would considerably be more useful in practice. 
Third, the constant delay could be replaced by a distributed one such as
$\int_{\R} \rho(\delta)\, S(t-\tau+\delta) I(t-\tau+\delta)\,\textup d\delta$ with a smooth density $\rho$ centered at the origin. A distributed delay may provide a more realistic representation of heterogeneous latent periods and would remove the derivative jumps at multiples of $\tau$ that the
method of steps produces. Whether it also relaxes the positivity conditions is open.
%
%
\section*{Acknowledgments}
A.~Rupp has been supported by the Deutsche Forschungsgemeinschaft (DFG, German Research Foundation) -- 577175348. 
Furthermore, the authors thank A.~Moradi for her contributions during the early stage of the paper. 

\section*{Declaration on the use of generative AI}
The authors used Claude (Anthropic) to polish the language of the manuscript and to assist with implementing the numerical experiments; all ideas, results, proofs and conclusions are the authors' own, and all AI-assisted text and code were checked by the authors, who take full responsibility for the content.
%
%
\printbibliography
\end{document}